\documentclass[11pt]{article}
\usepackage[margin=1in]{geometry}
\usepackage[T1]{fontenc}
\usepackage[utf8]{inputenc}
\usepackage{lmodern}
\usepackage{amsmath,amssymb,amsthm,mathtools}
\usepackage{microtype,booktabs,graphicx,tikz}
\usepackage{needspace}
\usepackage[font=small,labelfont=bf,margin=8pt]{caption}
\definecolor{marine}{RGB}{31,78,158}   
\definecolor{oxide}{RGB}{192,57,43}    
\definecolor{slate}{RGB}{55,65,81}     
\usepackage[colorlinks=true,linkcolor=blue,citecolor=blue,urlcolor=blue,
  pdftitle={A Linear Programming Characterization of the Density-Stability Trade-off for Exponential Frames},
  pdfauthor={Xinpeng Huang},pdfsubject={Sampling in Paley-Wiener spaces}]{hyperref}
\numberwithin{equation}{section}
\newtheorem{theorem}{Theorem}[section]
\newtheorem{proposition}[theorem]{Proposition}
\newtheorem{lemma}[theorem]{Lemma}
\newtheorem{corollary}[theorem]{Corollary}
\theoremstyle{definition}

\newtheorem*{remark}{Remark}
\newcommand{\R}{\mathbb R}
\newcommand{\C}{\mathbb C}
\newcommand{\Z}{\mathbb Z}
\newcommand{\dd}{\,\mathrm d}
\newcommand{\one}{\mathbf 1}
\newcommand{\supp}{\operatorname{supp}}

\newcommand{\PW}{\mathrm{PW}}

\newcommand{\LP}[1]{\mathsf{LP}_{\mathrm{#1}}}
\newcommand{\Full}{\LP{full}}
\newcommand{\Fou}{\LP{Fou}}
\newcommand{\Win}{\LP{win}}
\newcommand{\Tran}{\LP{tran}}
\newcommand{\DefLP}{\LP{def}}
\newcommand{\UU}{\mathcal U}
\newcommand{\DD}{\mathcal D}
\newcommand{\PP}{\mathcal P}
\newcommand{\EE}{\mathcal E}
\newcommand{\om}{\Omega_S}
\newcommand{\norm}[1]{\lVert #1\rVert}
\newcommand{\ip}[2]{\langle #1,#2\rangle}
\newcommand{\df}{\widehat f}
\newcommand{\dP}{\widehat P}

\newcommand{\doi}[1]{\href{https://doi.org/#1}{doi:#1}}
\newcommand{\arxiv}[1]{\href{https://arxiv.org/abs/#1}{arXiv:#1}}
\newcommand{\E}{\mathbb E}
\newcommand{\tr}{\operatorname{tr}}
\newcommand{\TT}{\mathsf T}
\newcommand{\X}{\mathcal X}

\title{A Linear Programming Characterization of the Density--Stability Trade-off for Exponential Frames}
\author{Xinpeng Huang}
\date{}
\begin{document}
\maketitle
\begin{abstract}
The exponential orthonormal basis problem ($\kappa=1$) and the Riesz basis problem ($\kappa<\infty$) are the two endpoints of a single curve of sampling densities, whose isometric endpoint is the translative packing linear program. Inspired by this linear-programming view, we extend the method to sampling at a prescribed bound ratio: for a measurable spectrum $S$ of finite positive volume and $1\le\kappa<\infty$, let $\DD_S(\kappa)$ be the least lower Beurling density of a weighted exponential frame for $L^2(S)$ whose frame bounds have ratio at most $\kappa$. We prove that $\DD_S(\kappa)=\Full(S,\kappa)\ge|S|$ is the value of a full linear program over stationary laws of sampling configurations. The excess over $|S|$ equals the mean number of unused sites plus the trace density of the projection onto the synthesis kernel; hence $\DD_S(\kappa)=|S|$ if and only if $L^2(S)$ carries a weighted exponential Riesz basis of ratio at most $\kappa$. The Fourier LP with its window version, the transfer LP and the synthesis defect LP are three natural relaxations of this program that make the curve computable in the cases below.

For two intervals of total length one with a positive gap $h$ at most half the shorter length, the transfer LP gives the exact density $1+h$ for $1\le\kappa<3$. For $S_h=[0,\tfrac12]\cup[\tfrac12+h,1+h]$ with $0<h\le\tfrac14$ the density drops to one at $\kappa=3$. For every $0<h<1/2$ the optimal weighted and unweighted Riesz ratios equal three, which settles the equal-length case of a question of Kozma, Nitzan and Olevskii. On two intervals the finite dual certificates of the full program approach the exact value at rate $O(\log R/R)$, yet no finite list attains it.

On balls in $d\ge2$ the synthesis defect LP gives a relative excess of at least $\exp(-75d^2\sqrt\kappa)$ at every finite ratio. Over all spectra of volume one the worst-case density at bounds $1\pm\epsilon$ has order $\epsilon^{-2}$, with leading constants one and four in the Fourier LP and in the sparsification bound. For a ball of volume one and $\kappa-1=2^{-\theta d}$, a classical Bessel test matches the sparsification bound on the exponential scale for $0\le\theta\le\tfrac34-\tfrac12\log_2 e$, where the minimum density is $2^{2\theta d+o(d)}$.
\end{abstract}



\section{Introduction}\label{sec:intro}

\subsection{Exponential bases and the stability of sampling}

Let $S\subset\R^d$ be measurable with $0<|S|<\infty$. We use the Fourier convention
\[
 e_\xi(y)=e^{2\pi i\xi\cdot y},\qquad
 \df(\xi)=\int_S f(y)\overline{e_\xi(y)}\dd y,\qquad
 \PW(S)=\{\df:f\in L^2(S)\}.
\]
Functions on $S$ are extended by zero, and inner products are linear in the first argument. The identity
\[
             \df(\lambda)=\ip f{e_\lambda}_{L^2(S)}
\]
identifies sampling in the Paley--Wiener space $\PW(S)$ with Fourier analysis on $S$. Under this identification the exponentials on $S$ correspond to the reproducing kernels of $\PW(S)$.

If $\{|S|^{-1/2}e_\lambda\}_{\lambda\in\Lambda}$ is an orthonormal basis of $L^2(S)$, then $F\mapsto (|S|^{-1/2}F(\lambda))_{\lambda\in\Lambda}$ maps $\PW(S)$ unitarily onto $\ell^2(\Lambda)$. The samples determine $F$ isometrically and can be prescribed independently. For a convex body $S$, the theorem of Lev and Matolcsi \cite{LM} characterizes the existence of such a basis by translational tiling. If one requires only a bounded isomorphism onto $\ell^2(\Lambda)$, the corresponding question is whether $L^2(S)$ admits a Riesz basis of exponentials.

Two intervals already distinguish these problems. Kohlenberg \cite{Kohlenberg} treated equal lengths, and Seip \cite{Seip} constructed an exponential Riesz basis for every union of two intervals. In contrast, the classification of {\L}aba \cite{Laba} imposes arithmetic conditions on the endpoints for an orthonormal basis to exist. Kozma and Nitzan \cite{KN,KNd} established existence of Riesz bases for all finite unions of intervals and, more generally, finite unions of axis-parallel boxes.

Kozma, Nitzan and Olevskii \cite[Theorem~2]{KNO} exhibited a bounded set on the line, a countable union of intervals, admitting no such basis. The long-standing problem for the disk was recently resolved in the negative. Wan \cite{Wan} and Ortega-Cerd\`a \cite{OC} proved nonexistence for the disk and for planar triangles. Ortega-Cerd\`a's result also covers balls in every dimension $d\ge2$ and, more generally, bounded convex domains with $C^2$ boundary in these dimensions.

Even when a basis exists, how stable can the sampling and interpolation maps be? For a Riesz basis write its bounds in the squared norm convention
\begin{equation}\label{eq:riesz-intro}
 A\sum_{\lambda\in\Lambda}|c_\lambda|^2
 \le \left\|\sum_{\lambda\in\Lambda}c_\lambda e_\lambda\right\|_{L^2(S)}^2
 \le B\sum_{\lambda\in\Lambda}|c_\lambda|^2
\end{equation}
for finitely supported coefficients. The same optimal bounds hold for the analysis operator. We measure stability by the ratio $\kappa=B/A$, which is unchanged by a common rescaling.

Before the nonexistence results for the disk, Kozma, Nitzan and Olevskii \cite[Theorem~3]{KNO} obtained a quantitative obstruction. On the disk of area one, a hypothetical exponential Riesz basis with bounds $K^{-1},K$ in \eqref{eq:riesz-intro} would have to satisfy $K\ge\sqrt{(1+\sqrt5)/2}$. These symmetric bounds imply $B/A\le K^2$ for the optimal bounds. Their argument starts with a function concentrated on a small disk. Translating its exponential expansion changes the phases of the coefficients while preserving their squared sum. Comparing the energy on different translates then constrains the Riesz bounds. We shall use this idea to study systems with redundant samples, for which a lower bound on synthesis is no longer available.

\subsection{Fourier linear programming and isometric sampling}

A second approach to sampling comes from linear programming in sphere packing. Here one optimizes an auxiliary function subject to sign conditions on the function and its Fourier transform; duality converts the optimal value into a bound for a geometric extremal problem. Delsarte's linear program \cite{DG} is the origin of this circle of ideas. In Euclidean space Gorbachev \cite{Gor2000} solved an extremal problem for entire functions of exponential spherical type and connected it with the Levenshtein bound on the sphere packing density in $\R^n$; this is one of the sources of the linear-programming method in the Euclidean setting. Cohn and Elkies \cite{CE} formulated the linear program for translative packings in the Schwartz class, where the geometric constraint is the exclusion condition on pairwise differences. The sharp bounds in dimensions eight and twenty-four were obtained by Viazovska \cite{V} and by Cohn, Kumar, Miller, Radchenko and Viazovska \cite{CKMRV}, respectively.

The same dual viewpoint gives lower bounds for spherical designs and positive cubature \cite{Yudin,Xu,Gor}; Gorbachev \cite{Gor2026} recently obtained a new lower bound for spherical designs. The transfer of this machinery from packing and designs to quadrature and sampling is the conceptual starting point of this paper: the frame inequality takes the place of the packing constraint, and the value of the resulting linear program bounds the density of the sampling sites. In earlier work \cite{H} we used local Paley--Wiener limits and packing bounds to estimate the redundancy of asymptotically isometric sampling. Here we work directly in Paley--Wiener spaces, allow the ratio of the frame bounds to vary, and obtain an exact linear program together with the Fourier, transfer and synthesis-defect relaxations that determine the density--stability curve. In this sense the Fourier and window LPs of Sections~\ref{sec:lower} and~\ref{sec:windows} are the sampling counterparts of the Delsarte--Gorbachev--Cohn--Elkies programs: at $\kappa=1$ the translative packing program is recovered (Proposition~\ref{prop:sign}), and $q(\kappa)$ deforms it for $\kappa>1$.

\subsection{Density and stability of exponential frames}

The Riesz bound problem and the problem of isometric sampling redundancy meet in the study of exponential frames. We seek positive weights $w_\lambda$ and sampling sites $\Lambda$ such that
\[
 A\norm f_2^2\le\sum_{\lambda\in\Lambda}w_\lambda|\df(\lambda)|^2
             \le B\norm f_2^2,\qquad f\in L^2(S).
\]
This is the frame inequality for $\{\sqrt{w_\lambda}e_\lambda\}_{\lambda\in\Lambda}$. Write $r=D^-(\Lambda)/|S|$ for the sampling density relative to Landau's critical density \cite{Landau}, and $\kappa=B/A$ for the ratio of the frame bounds.

\emph{At critical density} ($r=1$), we ask how small $\kappa$ can be. Every exponential Riesz basis has critical density, so a lower bound on $\kappa$ here constrains its Riesz bounds. A frame at critical density can still be redundant, as one sees by adding a single frequency to the Fourier basis on an interval. For a separated unweighted exponential frame, Enstad and van Velthoven \cite[Theorem~1.1]{EV} characterize critical lower density by the existence of a weak limit of translates of $\Lambda$ that yields a Riesz basis.

\emph{At isometry} ($\kappa=1$), we ask how small $r$ can be. The weights can then be rescaled to give an exact norm identity. An exponential orthonormal basis realizes the common point $(r,\kappa)=(1,1)$.

The sparsification theorem of Batson, Spielman and Srivastava (BSS) \cite{BSS} selects a small weighted subframe of a finite Parseval frame. Nitzan, Olevskii and Ulanovskii \cite{NOU} used the solution of the Kadison--Singer problem \cite{MSS} to construct unweighted exponential frames on sets of finite measure in $\R$. For compact $S\subset\R^d$, Bownik and van Velthoven \cite{BV} refined BSS sparsification to obtain unweighted frames of uniform density at most $(1+\delta)|S|$ with bounds $A(\delta)|S|,B(\delta)|S|$ for every $\delta>0$.

We ask how much density is necessary at a prescribed ratio $\kappa$, even when both the sites and their positive weights can be chosen freely.

\subsection{An exact linear programming characterization}

Put $V=|S|$ and $Q_R(x)=x+(-R/2,R/2)^d$. We use the Beurling densities
\[
 D^-(\Lambda)=\liminf_{R\to\infty}\inf_x\frac{\#(\Lambda\cap Q_R(x))}{R^d},
 \qquad
 D^+(\Lambda)=\limsup_{R\to\infty}\sup_x\frac{\#(\Lambda\cap Q_R(x))}{R^d}.
\]
We count distinct sites, independently of their weights. When both values agree we denote the common value by $D(\Lambda)$. We also use sampling measures $\sigma$ satisfying
\begin{equation}\label{eq:frame}
 A\norm f_2^2\le Q_\sigma(f):=\int_{\R^d}|\df(\xi)|^2\dd\sigma(\xi)
           \le B\norm f_2^2,\qquad f\in L^2(S),\quad 0<A\le B<\infty.
\end{equation}
For a locally finite set $\Lambda$ take $\sigma=\sum_{\lambda\in\Lambda}w_\lambda\delta_\lambda$ with $w_\lambda>0$. Define the minimum density at prescribed stability by
\begin{equation}\label{eq:cost}
 \DD_S(\kappa)=\inf_{\Lambda,w}\{D^-(\Lambda):\
     \kappa^{-1}\norm f_2^2\le Q_\sigma(f)\le\norm f_2^2\ \text{for all } f\in L^2(S)\}.
\end{equation}
Here $1\le\kappa<\infty$, and the empty infimum is $+\infty$. Rescaling the weights gives exactly the class $B/A\le\kappa$. The minimum relative excess is $\DD_S(\kappa)/V-1$.

View the sites from a point chosen uniformly in a large cube. Any weak limit of these laws is stationary, meaning invariant under simultaneous translation of all sites. Write $Z=(\eta,\sigma)$ for the counting and sampling measures. The \emph{full linear program} (full LP) minimizes $\E_\Pi\eta([0,1)^d)$ over stationary laws $\Pi$ with $0\le\sigma\le V^{-1}\eta$ and the local mass bound supplied by the upper frame inequality. To enforce the frame bounds on individual configurations, impose
\begin{equation}\label{eq:fullintro}
 \kappa^{-1}\norm f_2^2\E_\Pi h
 \le\E_\Pi[h(Z)Q_\sigma(f)]
 \le\norm f_2^2\E_\Pi h .
\end{equation}
Here $h\ge0$ is bounded and continuous and $f\in L^2(S)$ has bounded support. All integrands are fixed, so these constraints are linear in $\Pi$.

\begin{theorem}[Density and stability]\label{thm:full}
For every measurable $S\subset\R^d$ of finite positive volume and every $1\le\kappa<\infty$,
\begin{equation}\label{eq:exact}
                 \Full(S,\kappa)=\DD_S(\kappa)\ge V.
\end{equation}
Here $\Full(S,\kappa)$ denotes the value of the full LP. Every finite value is attained both by a stationary law and by a deterministic weighted frame. The function $\DD_S$ is right-continuous, including at $\kappa=1$. At critical density,
\begin{equation}\label{eq:weightediff}
 \DD_S(\kappa)=V
 \quad\Longleftrightarrow\quad
 \begin{gathered}
 L^2(S)\ \text{has a weighted exponential Riesz basis}\\[-2pt]
 \text{with ratio of squared-norm bounds at most }\kappa .
 \end{gathered}
\end{equation}
Every minimizing law at intensity $V$ gives such a basis almost surely.
\end{theorem}

Thus a finite budget $D^-\le R$ is feasible at ratio at most $\kappa$ precisely when $\Full(S,\kappa)\le R$. Two special cases recover the original basis problems.
\begin{gather}
 \Full(S,1)=V
  \iff L^2(S)\text{ has an exponential orthonormal basis},\label{eq:orth}\\
 \Full(S,\kappa)=V\ \text{for some finite }\kappa
  \iff L^2(S)\text{ has an exponential Riesz basis}.\label{eq:riesziff}
\end{gather}
In \eqref{eq:orth} the exponentials are normalized by $V^{-1/2}$. At prescribed $\kappa$ the weights matter. Removing them guarantees a ratio of at most $\kappa^2$.

The systems approaching the infimum may vary, with neither uniform separation nor a common positive lower bound on the weights. Enstad and van Velthoven \cite{EV} start from a fixed separated system. Ortega-Cerd\`a \cite{OC} obtains a stationary system by translating a hypothetical Riesz basis. Here we average translates of a sequence of weighted frames. The characterization of \cite{EV} concerns individual separated unweighted systems and their weak limits; Theorem~\ref{thm:full} instead determines the value of the optimization problem over all weighted stationary laws, including nonseparated configurations, and yields the excess decomposition \eqref{eq:defect}.

\subsection{Two examples at critical density}

The graph of $\DD_S$ can jump to critical density at a finite ratio or approach it only as $\kappa\to\infty$. We give an explicit example of each behavior.

\begin{theorem}[Two intervals of equal length]\label{thm:bands}
Let $S_h=[0,1/2]\cup[1/2+h,1+h]$.
\begin{enumerate}
\setlength{\itemsep}{2pt}\setlength{\parskip}{0pt}
\item[(i)] For every $h\ge0$, $S_h$ admits an unweighted exponential Riesz basis with bounds $1/2,3/2$.
\item[(ii)] For $0<h<1/2$ the optimal weighted and unweighted Riesz ratios both equal three. The frequencies $2\Z+\{-1/3,1/3\}$ attain this ratio for every such $h$.
\item[(iii)] For $0<h\le1/4$ the entire density curve is
\begin{equation}\label{eq:curve}
 \DD_{S_h}(\kappa)=
 \begin{cases}
  1+h,&1\le\kappa<3,\\
  1,&3\le\kappa<\infty .
 \end{cases}
\end{equation}
\end{enumerate}
\end{theorem}

\begin{theorem}[Balls]\label{thm:ball}
Let $\mathbb B\subset\R^d$ be a ball of positive radius, $d\ge2$. For every $1\le\kappa<\infty$,
\begin{equation}\label{eq:ballgap}
                  \frac{\DD_{\mathbb B}(\kappa)}{|\mathbb B|}-1\ge \exp(-75d^2\sqrt\kappa).
\end{equation}
Moreover $\DD_{\mathbb B}(\kappa)\downarrow |\mathbb B|$ as $\kappa\to\infty$.
\end{theorem}

For the first result, consider in particular
\begin{equation}\label{eq:first}
          S_* = S_{1/4}=[0,1/2]\cup[3/4,5/4].
\end{equation}
Kozma, Nitzan and Olevskii \cite{KNO} use $4S_*=[0,2]\cup[3,5]$ to illustrate failure of orthogonality. In the remark before their Theorem~3 they ask for uniform Riesz bounds on unions of two intervals of total length one in $[0,2]$. They single out $S_h$ as $h\downarrow0$. Part~(i) answers their question for equal lengths, even without a restriction on the gap. The same argument extends the first branch of \eqref{eq:curve} to unequal lengths when $h$ is at most half the shorter length. The unequal-length case of the question in \cite{KNO} remains open.

On $S_*$ the minimum density jumps from $5/4$ to one at $\kappa=3$. This shows that the right-continuity in Theorem~\ref{thm:full} is sharp. Selecting and reweighting frequencies from the Fourier basis of $[0,5/4]$ delays the jump to five.

For a ball the qualitative gap follows from \eqref{eq:riesziff} and the nonexistence results of Ortega-Cerd\`a and Wan \cite{OC,Wan}. The quantitative bound \eqref{eq:ballgap} uses the moving balls of \cite{Wan} to estimate the trace density of the projection onto the synthesis kernel.

\subsection{Three relaxations of the full LP}\label{sec:derived}

By Lemma~\ref{lem:continuous}, the constraints \eqref{eq:fullintro} give the frame
bounds almost surely on $S$. The same bounds hold on every translate of $S$,
since translation changes only the phase of the Fourier transform.
For the rest of the introduction take $|S|=1$
unless otherwise stated, and write $\epsilon=(\kappa-1)/(\kappa+1)$, so the frame
bounds can be rescaled to $1\pm\epsilon$.

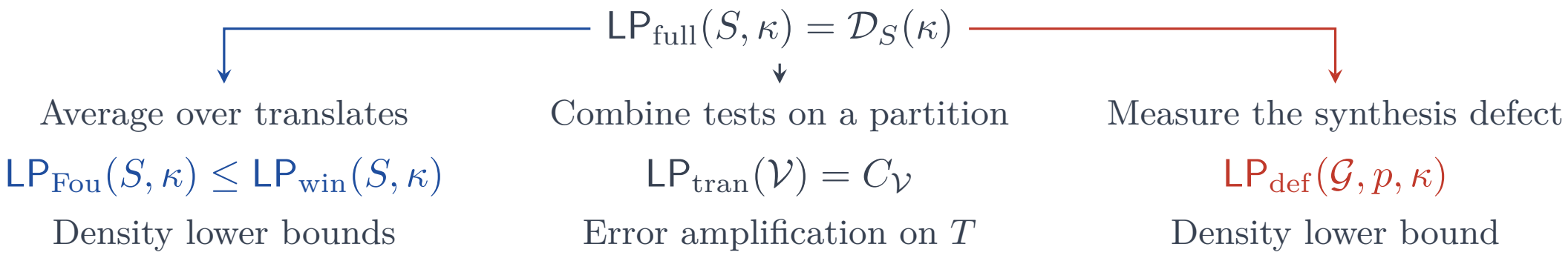
\begin{center}
\begin{tikzpicture}[x=1cm,y=1cm,font=\small,>=stealth]
 \node[text=slate] (full) at (0,0) {$\Full(S,\kappa)=\DD_S(\kappa)$};
 \draw[->,marine,semithick] (full.west) -| (-4.95,-.49);
 \draw[->,slate,semithick] (full.south) -- (0,-.49);
 \draw[->,oxide,semithick] (full.east) -| (4.95,-.49);
 \node[font=\footnotesize,text=slate] at (-4.95,-.78) {Average over translates};
 \node[font=\footnotesize,text=slate] at (0,-.78) {Combine tests on a partition};
 \node[font=\footnotesize,text=slate] at (4.95,-.78) {Measure the synthesis defect};
 \node[text=marine] at (-4.95,-1.32) {$\Fou(S,\kappa)\le\Win(S,\kappa)$};
 \node[text=slate] at (0,-1.32) {$\Tran(\mathcal V)=C_{\mathcal V}$};
 \node[text=oxide] at (4.95,-1.32) {$\DefLP(\mathcal G,p,\kappa)$};
 \node[font=\footnotesize,text=slate] at (-4.95,-1.84) {Density lower bounds};
 \node[font=\footnotesize,text=slate] at (0,-1.84) {Error amplification on $T$};
 \node[font=\footnotesize,text=slate] at (4.95,-1.84) {Density lower bound};
\end{tikzpicture}
\end{center}

The \emph{Fourier LP} averages energy over translates and uses Fourier positivity
to bound the intensity of the sites. The \emph{window LP} also optimizes the
distribution of the translation centers.

The \emph{transfer LP} combines a finite family $\mathcal V$ of tests on a partition
of $T$. It gives the best error factor $C_{\mathcal V}$ for these tests.
If $C_{\mathcal V}\epsilon<1$, the same sites sample on $T$ and have density at
least $|T|$ (Proposition~\ref{prop:transfer}). This gives the plateau in \eqref{eq:curve}.

The \emph{synthesis defect LP} uses a family $\mathcal G$ of paired translates
and a polynomial $p$ for approximate reconstruction. The overlap of the regions
gained in moving from one translate to the other bounds the energy that can
escape reconstruction. The remaining deficit forces excess density
(Proposition~\ref{prop:defectLP}). On a ball this gives a strict gap for every
finite $\kappa$, including the range where neither the window LP nor the
volume bound from transfer improves on the critical density.

\paragraph{The Fourier LP.}
Averaging over $x\in S$ introduces the overlap
$\int_S\one_{S-x}(z)\dd x=|S\cap(S+z)|$.
At isometry only the displacements with positive overlap enter the packing problem.
Away from isometry the amount of overlap matters.

The covariogram and the function measuring the allowed distortion are
\begin{equation}\label{eq:cov}
 g_S(z)=|S\cap(S+z)|,\qquad q(\kappa)=\frac{(\kappa-1)^2}{4\kappa}.
\end{equation}
If $\chi=\one_S$ and $\widetilde\chi(z)=\chi(-z)$, then $g_S=\chi*\widetilde\chi$. Hence $g_S$ is continuous, $\widehat g_S=|\widehat\chi|^2$, and $g_S(0)=\int g_S=1$. Let $\PP_S$ be the class of real even Schwartz functions $P$ on $\R^d$ satisfying
\begin{equation}\label{eq:tests}
 P\le g_S,\qquad \dP\ge0,\qquad \dP(0)>0.
\end{equation}
A small multiple of the autocorrelation of a nonnegative smooth bump near the origin belongs to this class. Fourier inversion gives $0<P(0)\le1$.

Each $P\in\PP_S$ gives a linear constraint on the intensity $r$ of any feasible
law (Section~\ref{sec:lower}). Keeping only these constraints gives the Fourier LP
\begin{equation}\label{eq:feas}
 \Fou(S,\kappa)=\inf\bigl\{r\ge0:
 \dP(0)\le r\bigl(P(0)+q(\kappa)\bigr)\ \text{for all } P\in\PP_S\bigr\}.
\end{equation}
Since $P(0)>0$, we can solve each constraint for $r$. We keep the critical
density bound $r\ge1$ separate.

\begin{theorem}[Fourier LP bound]\label{thm:main}
For every measurable $S$ of volume one and every sampling measure satisfying
\eqref{eq:frame} with $\kappa=B/A$,
\begin{equation}\label{eq:main}
 D^-(\supp\sigma)\ge\max\{1,\Fou(S,\kappa)\},\qquad
 \Fou(S,\kappa)=\sup_{P\in\PP_S}\frac{\dP(0)}{P(0)+q(\kappa)}.
\end{equation}
For fixed $S,A,B$ the estimate is uniform over the sampling measures.
More precisely, the infimum over these measures may be taken inside the lower limit
defining $D^-$. For a purely atomic measure one may count the distinct atoms directly.
\end{theorem}

At the two endpoints the constraints recover Proposition~\ref{prop:sign} and Corollary~\ref{cor:critical}. For $\kappa>1$ one has $\Fou(S,\kappa)\le1/q(\kappa)=\epsilon^{-2}-1$.

\paragraph{The window LP.}
The window LP, defined in Section~\ref{sec:windows}, optimizes the distribution of the translation center. Theorem~\ref{thm:window} gives
\begin{equation}\label{eq:hierarchy}
 \Fou(S,\kappa)\le\Win(S,\kappa)\le\Full(S,\kappa)=\DD_S(\kappa).
\end{equation}
The first inequality can be strict, as the example in Section~\ref{sec:windows} shows.

\subsection{Near-isometry in the worst case and in high dimension}

At fixed dimension, how much density can a spectrum require as $\epsilon\downarrow0$? Let $\UU_d$ consist of finite unions of cells of a common cubical grid, of total volume one.

\begin{theorem}[Optimal density order near isometry]\label{thm:worst}
For every $d\ge1$ and $\kappa>1$,
\begin{align}
 \sup_{S\in\UU_d}\Fou(S,\kappa)&=\frac{4\kappa}{(\kappa-1)^2}, \label{eq:sharpLP}\\
 \max\left\{1,\frac{4\kappa}{(\kappa-1)^2}\right\}
 &\le\sup_{|S|=1}\DD_S(\kappa)
 \le\left(\frac{\sqrt\kappa+1}{\sqrt\kappa-1}\right)^2. \label{eq:worst}
\end{align}
Taking either supremum over grid unions or over all spectra of volume one gives the same value. Both are infinite at $\kappa=1$.
\end{theorem}

In terms of the tolerance $0<\epsilon<1$, \eqref{eq:worst} reads
\begin{equation}\label{eq:eps}
 \max\{1,\epsilon^{-2}-1\}
 \le \sup_{|S|=1}\DD_S\left(\frac{1+\epsilon}{1-\epsilon}\right)
 \le \frac{(1+\sqrt{1-\epsilon^2})^2}{\epsilon^2}.
\end{equation}
The upper bound is the BSS guarantee \cite[Theorem~3.1]{BSS} for complex Parseval frames \cite[Theorem~3.1]{BSU}; for compact spectra in $\R$ the same bound, in the parametrization by $\kappa$, is the near-critical frame theorem of \cite{BV}. The converse allows arbitrary sites and positive weights. Thus the exponent two is sharp, with leading constants one and four in the two estimates. The worst spectrum can vary with $\epsilon$. Every fixed bounded spectrum admits tight sampling at finite density by zero extension to a box.

\paragraph{A single geometric family.}
Let $\mathbb B_d=\mathbb B(0,R_d)$ have volume one. We prescribe $\theta\ge0$ bits of accuracy per dimension in the excess $\kappa_d-1$ and write
\begin{equation}\label{eq:regime}
 \kappa_d=1+a_d,\qquad 0<a_d\le1,\qquad
 a_d=2^{-\theta d+o(d)},\qquad F_d(\theta)=\frac1d\log_2\DD_{\mathbb B_d}(\kappa_d).
\end{equation}
Here $F_d$ depends on the chosen sequence. For the classical Bessel test put
\[
 b=\tfrac32-\log_2 e,\qquad \theta_*=\tfrac b2=0.02865247\ldots,\qquad
 \alpha=b+\tfrac12=0.55730495\ldots .
\]

\begin{theorem}[Near-isometric sampling on balls]\label{thm:highdim}
For every sequence in \eqref{eq:regime},
\begin{equation}\label{eq:ratesandwich}
 L_{\rm B}(\theta)\le\liminf_{d\to\infty}F_d(\theta)
 \le\limsup_{d\to\infty}F_d(\theta)\le U(\theta):=\min\{2\theta,1\},
\end{equation}
where
\begin{equation}\label{eq:explicitrate}
 L_{\rm B}(\theta)=
 \begin{cases}
 2\theta,&0\le\theta\le\theta_*,\\
 b+\tfrac12\log_2(2-2^{2b-4\theta}),&\theta>\theta_* .
 \end{cases}
\end{equation}
In particular, for $0\le\theta\le\theta_*$ the minimum density satisfies
\begin{equation}\label{eq:rates}
             \DD_{\mathbb B_d}(\kappa_d)=2^{2\theta d+o(d)} .
\end{equation}
\end{theorem}

Thus the ball alone attains the BSS exponent over a range of accuracies. The value $\theta_*$ is the endpoint of the range proved by this test. For larger $\theta$, dilating the same test gives the second branch of $L_{\rm B}$, which tends to $\alpha$ as $\theta\to\infty$.

\subsection{Organization}
Sections~\ref{sec:full} and~\ref{sec:critical} develop the full LP and its two endpoints.
Section~\ref{sec:proof} derives the Fourier and window LPs and proves the BSS upper bound.
Section~\ref{sec:bands} develops the transfer LP for intervals.
Section~\ref{sec:ball} derives the defect LP, applies it to balls and compares the three bounds. Sections~\ref{sec:worst} and~\ref{sec:highdim} prove the near-isometry results.

\section{The full linear program}\label{sec:full}
\subsection{The state space and the frame constraints}

Write $V=|S|$ and $K=[0,1)^d$. A configuration $Z=(\eta,\sigma)$ consists of a locally finite counting measure, with multiplicities allowed, and a positive Radon measure on $\R^d$. The state space $\mathcal X_S$ is defined by
\begin{equation}\label{eq:state}
        0\le\sigma\le V^{-1}\eta,\qquad
        \sup_{u\in\R^d}\sigma(u+(0,1)^d)\le C_S .
\end{equation}
The weights can vanish in a limit and several sites can merge. Recording the count separately accommodates both phenomena.

To fix $C_S$, apply the normalized upper bound to $e_t$ and obtain
$\int|\widehat{\one_S}(\xi-t)|^2\dd\sigma(\xi)\le V$. Choose $\delta>0$ with $|\widehat{\one_S}|\ge V/2$ on the ball of radius $\delta$ about zero. Every translate of this ball has mass at most $4/V$. Take $C_S$ to be $4/V$ times the number of such balls in a fixed finite cover of the closed unit cube. Evaluating at an atom itself gives its mass bound $1/V$. These arguments apply also to a general positive sampling measure with upper bound one.

Use the vague topology on both measures, that is, convergence on continuous compactly supported functions. The space of positive Radon measures on $\R^d$ is Polish in this topology. Locally finite counting measures with multiplicities form a closed subspace. Indeed local mass bounds on slightly larger compact sets allow extraction of convergent lists of atoms on each compact region, with coincident limits counted repeatedly. Domination in \eqref{eq:state} is closed by testing against nonnegative functions, and the mass of an open set is lower semicontinuous. Hence $\mathcal X_S$ is Polish. The simultaneous translation $\tau_t$ of both measures by $t$ is continuous. A probability $\Pi$ on $\mathcal X_S$ is stationary if $(\tau_t)_*\Pi=\Pi$ for every $t$.

Write $I(\Pi)=\E_\Pi\eta(K)$. For a stationary law of finite intensity, its mean counting measure is $I(\Pi)\dd x$ by translation invariance. Thus $I(\Pi)=\E_\Pi\eta(\phi)$ for any fixed continuous compactly supported $\phi\ge0$ of integral one. The identity also holds at infinity by covering $K$ with translates of a region where $\phi$ is bounded below. Define $\Full(S,\kappa)$ as the infimum of $I(\Pi)$ over stationary laws satisfying \eqref{eq:fullintro}.

\begin{lemma}\label{lem:continuous}
For each $f\in L^2(S)$ of bounded support, $Q_\sigma(f)$ is bounded and continuous on $\mathcal X_S$. The constraints \eqref{eq:fullintro} are equivalent to the normalized frame bounds holding almost surely for every $f\in L^2(S)$ simultaneously.
\end{lemma}
\begin{proof}
For an integer $k>d/2$, bounded support gives $\df\in H^k(\R^d)$ by Plancherel. Sobolev embedding on enlarged unit cubes and bounded overlap give
\[
 \sum_{j\in\Z^d}\sup_{j+K}|\df|^2\le C_{d,k}\|\df\|_{H^k}^2<\infty .
\]
Cover each closed unit cube by a fixed number of open unit cubes. The resulting uniform tail estimate permits approximation of $Q_\sigma(f)$ by continuous integrals with compact cutoffs. It also applies to all positive measures satisfying the second condition in \eqref{eq:state}.

For each boundedly supported $f$, take as $h$ the positive part of each possible violation of the two inequalities. The expected square of each violation is zero. Intersect the resulting events over a countable dense rational complex linear subspace of boundedly supported functions in $L^2(S)$. The upper bound extends the analysis map by continuity. Each extended coordinate agrees with Fourier evaluation because $\|e_\lambda\|_2=\sqrt V$. The lower bound passes to the extension. The converse follows by integration.
\end{proof}

Testing only with $h=1$ would lose the sampling information. On $S=[0,1]$ give the sites $2\Z+\{0,1/2\}$ weight one and shift them uniformly over a period. The law obeys \eqref{eq:state}, with mean sampling measure equal to Lebesgue measure. The averaged norm identity therefore holds. Each realization contains two nonorthogonal unit vectors, which rules out a Parseval frame by applying the identity to either vector.

\subsection{The exact value and uniform large-cube counts}

The following formulation also treats measures that arise as limits of sampling arrays. For a positive measure let the count refer to its closed support, with an infinite count allowed. For a purely atomic measure the same proof allows the count of distinct positive atoms.

\begin{proposition}\label{prop:uniform}
With normalized bounds $1/\kappa,1$ in \eqref{eq:frame}, one has
\begin{equation}\label{eq:uniform}
 \lim_{R\to\infty}\inf_{\sigma,x}
     \frac{\#(\supp\sigma\cap Q_R(x))}{R^d}
     =\Full(S,\kappa)=\DD_S(\kappa).
\end{equation}
The first infimum permits all positive Radon sampling measures. Every finite optimum is attained by a stationary law. Almost every configuration under an optimal law yields a deterministic minimizer after unused sites and repetitions are discarded.
\end{proposition}
\begin{proof}
For a feasible stationary law of finite intensity, let $\Lambda$ be the set of distinct positive atoms of $\sigma$. It samples almost surely by Lemma~\ref{lem:continuous}. Since $\E\eta(Q_R(0))=I(\Pi)R^d$, Fatou's lemma along positive integers gives
\[
 \DD_S(\kappa)\le \E D^-(\Lambda)
 \le\E\liminf_{j\to\infty}j^{-d}\eta(Q_j(0))\le I(\Pi).
\]
The counts and lower densities are measurable. For the latter one may use integer side lengths and rational centers, shrinking cubes by a bounded amount before moving their centers. Thus $\DD_S\le\Full$. At equality with finite intensity $D^-(\Lambda)=\DD_S$ almost surely.

Write $c_R$ for the first infimum in \eqref{eq:uniform}. Packing a large cube with disjoint open cubes of side $R$ gives $c_R\le D^-(\Lambda)$ for each deterministic admissible frame, so $\sup_R c_R\le\DD_S$. Suppose $L=\liminf_{R\to\infty}c_R<\infty$. Choose sampling measures $\sigma_j$ and cubes $K_j$ of sides $R_j\to\infty$ with counts divided by $R_j^d$ tending to $L$. Keep only the part of $\sigma_j$ in $K_j$ and count its positive atoms once each by $\eta_j$. The restricted measure is finite atomic because the chosen count is finite.

Translate this pair by $-t$ for $t$ uniform in the concentric cube $K'_j$ of side $R_j-2\sqrt{R_j}$, and write $\Pi_j$ for its law. For every fixed $\psi\ge0$ continuous of compact support,
\[
       \E_{\Pi_j}\eta(\psi)
       \le \|\psi\|_1\,\eta_j(K_j)/|K'_j| .
\]
These estimates imply tightness. On each ball of an exhaustion use a continuous majorant of its indicator and Markov's inequality with summable error probabilities. The resulting uniform local mass bounds give relative compactness by vague compactness, jointly for both measures by domination. Prokhorov's theorem yields a weakly convergent subsequence. Its limit $\Pi$ is stationary since every fixed translation changes a vanishing fraction of $K'_j$. Lower semicontinuity of $\E\eta(\phi)$ yields $I(\Pi)\le L$.

The original translated measures satisfy the frame bounds by modulation. The truncation omits only mass outside a cube of radius $\sqrt{R_j}$ about zero in the translated coordinates. For every fixed boundedly supported $f$ the tail estimate of Lemma~\ref{lem:continuous} makes the error $o(1)$ uniformly in the translation. Hence \eqref{eq:fullintro} passes to $\Pi$. This proves $\Full\le L$ and all assertions in the finite case. If $L=\infty$, the preceding inequalities give the extended identity directly.
\end{proof}

\begin{corollary}\label{cor:continuity}
The function $\DD_S$ is nonincreasing and right-continuous on $[1,\infty)$ in the extended sense. For $S\subset S'$ up to null sets and an invertible linear map $T$,
\[
 \DD_S(\kappa)\le\DD_{S'}(\kappa),\qquad
 \DD_{TS}(\kappa)=|\det T|\,\DD_S(\kappa).
\]
Translation of the spectrum preserves $\DD_S$.
\end{corollary}
\begin{proof}
If $\kappa_j\downarrow\kappa$ with the values bounded, take minimizing laws. Their uniformly bounded intensities imply tightness by the preceding argument. Every weak limit satisfies the limiting constraints and has intensity at most $\lim_j\DD_S(\kappa_j)$. Monotonicity gives equality. An infinite limit is immediate. Inclusion follows by zero extension. Under $T$, push sites forward by $T^{-\mathsf T}$ and divide the weights by $|\det T|$. The transformed law is stationary and its count intensity is multiplied by $|\det T|$. Apply the inverse transformation for equality. Translation only changes Fourier phases.
\end{proof}

\begin{proposition}[Approximation of the spectrum]\label{prop:approx}
For fixed $\kappa$, if $S_j\uparrow S$ up to null sets, then $\DD_{S_j}(\kappa)\uparrow\DD_S(\kappa)$. More generally, for measurable spectra of finite positive measure,
\begin{equation}\label{eq:lsc}
 |S_j\mathbin{\triangle} S|\to0
 \quad\Longrightarrow\quad
 \DD_S(\kappa)\le\liminf_j\DD_{S_j}(\kappa).
\end{equation}
\end{proposition}
\begin{proof}
For an increasing sequence, monotonicity gives one direction. If the limit is finite, take minimizing stationary laws on $S_j$. They all live on the common space $\mathcal X_{S_1}$ since their frames restrict to $S_1$ and their atom weights are bounded by $1/|S_j|$. Their intensities are bounded. Take a weak limit along a subsequence as in Proposition~\ref{prop:uniform}. For each fixed $i$, every boundedly supported test in $L^2(S_i)$ satisfies \eqref{eq:fullintro} on the tail. Continuity on $\mathcal X_{S_1}$ follows from the same Sobolev estimate as in Lemma~\ref{lem:continuous}. Hence almost surely the normalized bounds hold simultaneously on every $L^2(S_i)$ and then on $L^2(S)$ by density. The upper bound on $S$ implies \eqref{eq:state} there. Lower semicontinuity of intensity gives the reverse inequality.

For \eqref{eq:lsc} choose a subsequence realizing the lower limit and thin it so that the symmetric differences have summable measures. The sets $E_j=S\cap\bigcap_{i\ge j}S_i$ increase to $S$ up to a null set and eventually have positive measure. Since $E_j\subset S_j$, the increasing case proves the claim.
\end{proof}

\subsection{The pointwise dual}\label{sec:dual}
\begin{remark}[Finite tests for strict lower bounds]
Normalize the nonzero elements of the dense subspace in Lemma~\ref{lem:continuous} to obtain $\mathcal U$. We may take these functions essentially bounded. Put
\[
 v_f(Z)=\operatorname{dist}(Q_\sigma(f),[\kappa^{-1},1])^2,\qquad
 F(Z)=\eta(\psi),\qquad \psi(x)=e^{-\pi |x|^2}.
\]
Each $v_f$ is bounded continuous. The cost $F$ may be infinite and has stationary expectation $I(\Pi)$. Then
\begin{equation}\label{eq:pointdual}
 \DD_S(\kappa)=
 \sup\ \inf_{Z\in\mathcal X_S}
 \left[F(Z)+\sum_{i=1}^k a_i v_{f_i}(Z)
 +\sum_{j=1}^l\big(H_j(\tau_{t_j}Z)-H_j(Z)\big)\right].
\end{equation}
The supremum is over finite lists, $a_i\ge0$, $f_i\in\mathcal U$, $t_j\in\R^d$, and real bounded continuous functions $H_j$ on $\mathcal X_S$.
Call the expression in brackets a finite dual certificate. Its infimum is at most $\DD_S(\kappa)$ by integration against any feasible law.

For the reverse bound fix $0\le\Gamma<\DD_S(\kappa)$. The laws with $\E F\le\Gamma$ form a compact set by lower semicontinuity and the tightness argument of Proposition~\ref{prop:uniform}, since $\psi$ has positive minimum on each compact set. No such law satisfies all the closed conditions $\E v_f=0$ and $\E(H\circ\tau_t-H)=0$. A finite subfamily already suffices. Denote its two vectors of functions by $v,U$. The convex set of triples $(s,\E v,\E U)$ over laws with $\E F\le s<\infty$ is closed by the same compactness argument. Strict separation from $(\Gamma,0,0)$ gives
\[
 \alpha\Gamma<\inf\{\alpha s+a\cdot\E v+b\cdot\E U\}.
\]
Here $\alpha\ge0$ since $s$ is unbounded above. If zero, it can be increased slightly since $s\ge0$. Normalize to $\alpha=1$, replace $a$ by its positive part and absorb $b$ into the $H_j$. Applying the inequality to point masses gives the pointwise bound. Let $\Gamma\uparrow\DD_S(\kappa)$.
\end{remark}

\section{Two endpoints: critical density and isometry}\label{sec:critical}
At critical density the trace density of an orthogonal projection detects redundant coefficients. At isometry the Fourier LP depends only on the displacements at which two translates of the spectrum overlap.

\subsection{The trace density and the excess over critical density}

Let a stationary law of finite intensity satisfy \eqref{eq:fullintro}. Use the distinct positive atoms $\Lambda$ of $\sigma$, and let $I_+=\E\#(\Lambda\cap K)$. The coefficient space is $\ell^2(\Lambda)$, with coordinate vectors $\delta_\lambda$. For a positive random operator $D$ on this space define its \emph{trace density}
\[
 \mathfrak t(D)=\E\sum_{\lambda\in\Lambda\cap K}
          \ip{D\delta_\lambda}{\delta_\lambda}.
\]
It is the mean of the diagonal entries of $D$ at the sites of one unit cube,
that is, the trace of $D$ normalized per unit volume; it is finite even though
$D$ acts on the infinite-dimensional space $\ell^2(\Lambda)$. In particular
$\mathfrak t(I)=I_+$ is the site intensity. We will need one identity for the
trace density. Write $M_s$ for modulation by $e_s$ and $J_s$ for relabeling
$\lambda$ by $\lambda+s$.

\begin{lemma}[Trace-density transfer]\label{lem:transfer}
Let $E\subset\R^d$ have finite measure. Suppose $C_Z:L^2(E)\to\ell^2(\Lambda)$ is a measurable uniformly bounded family satisfying
$C_{\tau_s Z}M_s=J_s C_Z$. Then
\begin{equation}\label{eq:transfer}
                  \mathfrak t(CC^*)=\E\norm{C\one_E}^2 .
\end{equation}
\end{lemma}
\begin{proof}
Apply Plancherel to $C_Z^*\delta_\lambda$ and use stationarity to obtain
\begin{align*}
 \mathfrak t(CC^*)&=\int_{\R^d}\E\sum_{\lambda\in\Lambda\cap K}
                    |(C_Z e_t)_\lambda|^2\dd t\\
 &=\int_{\R^d}\E\sum_{\lambda\in\Lambda\cap(K-t)}
                    |(C_Z\one_E)_\lambda|^2\dd t
 =\E\norm{C_Z\one_E}^2 .
\end{align*}
Here $e_t$ is restricted to $E$. The last equality uses Tonelli's theorem and $|K|=1$.
\end{proof}

The random operators used below are measurable. One can enumerate the finitely many sites in each half-open unit cube in lexicographic order and discard zero weights. Matrix elements of analysis and synthesis are then measurable. Strong limits of finite truncations and polynomial approximation on fixed spectral intervals give the same property for products, inverse square roots and the projections below. Relabeling makes the identities independent of the enumeration.

\begin{lemma}[Upper count for Riesz sequences]\label{lem:upper}
A weighted exponential Riesz sequence on $S$ with squared-norm bounds $1/\kappa,1$ is locally finite and has $D^+\le V$.
\end{lemma}
\begin{proof}
For any $N$ of its sites in a cube $Q$ of side $R$, let $W$ synthesize the corresponding vectors. Then $\kappa^{-1}I\le W^*W\le I$ and $w_\lambda\le V^{-1}$. The columns $h_j$ of $W(W^*W)^{-1/2}$ are orthonormal. If $Q^+$ is enlarged by $\sqrt R$ on each side, applying the norm bound on the change of columns pointwise in frequency gives
\[
 \sum_j\int_{(Q^+)^c}|\widehat h_j(t)|^2\dd t
 \le \frac{\kappa N}{V}\int_{|u|\ge\sqrt R}|\widehat{\one_S}(u)|^2\dd u=o(N).
\]
Inside $Q^+$, Bessel's inequality gives $\sum_j|\widehat h_j(t)|^2\le V$. Plancherel yields $N(1-o(1))\le V|Q^+|$ uniformly in the cube and finite selection. This proves both claims.
\end{proof}

\begin{proof}[Proof of Theorem~\ref{thm:full}]
Write $T$ for synthesis with columns $g_\lambda=\sqrt{w_\lambda}e_\lambda$ on $S$ and put $H=TT^*$. The map $C=T^*H^{-1/2}$ is an isometry. Since $T_{\tau_s Z}J_s=M_sT_Z$, it has the covariance required by Lemma~\ref{lem:transfer}. Its range projection is $I-P$, where $P$ is the orthogonal projection onto $\ker T$. Thus
\begin{equation}\label{eq:defect}
 \mathfrak t(I-P)=V,\qquad
 I(\Pi)-V=\E[\eta(K)-\#(\Lambda\cap K)]+\mathfrak t(P).
\end{equation}
Both contributions on the right are nonnegative. At equality each vanishes, also on every integer translate of $K$ by stationarity. All sites are used once and every diagonal entry of $P$ is zero almost surely. Since $\ip{P\delta_\lambda}{\delta_\lambda}=\|P\delta_\lambda\|^2$, this gives $P=0$. Synthesis is now injective as well as surjective, and $T^*T$ is unitarily equivalent to $H$. We obtain a Riesz basis with the original bounds.

Conversely a weighted Riesz basis with these bounds has $D^+\le V$ by Lemma~\ref{lem:upper}. Its lower density is at least $V$ by \eqref{eq:defect} and Proposition~\ref{prop:uniform}. This proves \eqref{eq:weightediff}. The remaining density and continuity assertions follow from Proposition~\ref{prop:uniform} and Corollary~\ref{cor:continuity}.
\end{proof}

The identity $\mathfrak t(I-P)=V$ is the per-volume form of the frame-measure identity of \cite{BL}, cf.\ \cite{BVV}: the summand $\ip{(I-P)\delta_\lambda}{\delta_\lambda}$ equals $\ip{k_\lambda}{h_\lambda}$ for the canonical dual frame. Here \eqref{eq:transfer} is applied to $C=T^*H^{-1/2}$.

The one-coefficient inequalities for a weighted basis give $1/\kappa\le Vw_\lambda\le1$. Removing the factors $\sqrt{Vw_\lambda}$ gives the normalized exponentials $e_\lambda/\sqrt V$ bounds $1/\kappa,\kappa$. This proves \eqref{eq:orth} and \eqref{eq:riesziff}, with no assertion that the unweighted ratio stays at most $\kappa$.

\subsection{Optimal Riesz bounds in a single program}\label{sec:ratios}

Let $\kappa_w(S)$ and $\kappa_u(S)$ be the infima of the squared-norm bound ratios of weighted and unweighted exponential Riesz bases, respectively, with value $+\infty$ if none exists. Adjoin a mark $b\in[0,1]$ fixed by translations to each configuration. Maximize $\E b$ over stationary laws of finite count intensity subject to
\begin{align}
 \norm f_2^2\E[bh]&\le\E[h Q_\sigma(f)]\le\norm f_2^2\E h,\label{eq:marked}\\
 \E[b\,\eta(\phi)]&\le V\E b.\label{eq:budget}
\end{align}
Here $\phi$ is the compactly supported probability density from Section~\ref{sec:full}, and $h$ may depend on the marks. Let $\alpha_w$ be the value. For $\alpha_u$ add a scalar mark $c\in[0,1/V]$, also fixed by translations, and restrict the state space to $\sigma=c\eta$. This is a closed condition on configurations. All integrands are fixed, so both optimizations are linear in the law.

\begin{proposition}\label{prop:ratios}
For $\star=w,u$, $\alpha_\star=1/\kappa_\star(S)$ with $1/\infty=0$. The maxima are attained, as are both best ratios whenever finite. Moreover
\[
                       \alpha_w^2\le\alpha_u\le\alpha_w .
\]
\end{proposition}
\begin{proof}
The empty configuration with $b=0$ is feasible. By the conditional test argument the bounds $b,1$ hold almost surely. For $t>0$, conditioning on $b\ge t$ preserves stationarity whenever this event has positive probability. By \eqref{eq:defect},
\[
 \E[\one_{\{b\ge t\}}\eta(\phi)]\ge V\,\mathbb P(b\ge t).
\]
Integrate in $t$ over $(0,1)$. By \eqref{eq:budget} equality holds for almost every $t$. Each such event of positive probability gives a basis of ratio at most $1/t$, with a common weight in the unweighted case. Taking $t$ up to the essential supremum gives $\E b\le1/\kappa_\star(S)$.

Conversely a basis yields a minimizing law at its ratio by averaging its translates as in Proposition~\ref{prop:uniform}. Keep the mark $b$ equal to the reciprocal ratio. For a common weight retain also the constant mark $c$ throughout. Both constraints follow since the intensity is $V$. For a positive supremum take such constant marks tending to it. Tightness at intensity $V$, compactness of the marks and lower semicontinuity of the count yield a limiting law with intensity at most $V$, hence exactly $V$. The criticality argument gives an optimal basis. The comparison follows from removing the weights as above.
\end{proof}

\begin{remark}[Finite Gram matrices]
For finite $F$ put $G_S(F)=(\widehat{\one_S}(\lambda-\mu)/V)_{\lambda,\mu\in F}$. The normalized exponentials admit a Riesz basis with bounds $0<A\le B$ exactly when some $R_j\to\infty$ and $F_j\subset Q_{R_j}(0)$ satisfy
\[
 \#F_j/R_j^d\to V,\qquad AI\le G_S(F_j)\le BI .
\]
Necessity follows by restriction. Conversely, the two-point minors give $|\widehat{\one_S}(\lambda-\mu)|/V\le1-A$ at distinct sites, hence uniform separation. Average over translates as in Proposition~\ref{prop:uniform}. Boundary layers of fixed width contain $O(R_j^{d-1})$ sites, so the limiting intensity is $V$. All finite Gram inequalities pass to the limit by continuity, giving Riesz sequences almost surely. For their synthesis $U$ set $C=(U^*U)^{-1/2}U^*$. Then $CC^*=I$ and $C^*C$ projects onto the span. By \eqref{eq:transfer}, $\E\|C\one_S\|^2=V$. Thus $\one_S$ lies in the closed span almost surely. Stationarity gives the same for every rational modulation simultaneously, hence for all modulations by continuity. This proves completeness.
\end{remark}

\subsection{The isometric endpoint and translative packing}\label{sec:packing}

Take $|S|=1$ for the rest of this section. For measurable spectra the appropriate open difference set is
\[
 \om=\{z:g_S(z)>0\}=\{z:|S\cap(S+z)|>0\}.
\]
Two translates have intersection of measure zero exactly when their displacement lies outside $\om$. For open $S$ one has $\om=S-S$. For a convex body it is the interior of $S-S$. Unlike the set of all pointwise differences, $\om$ is unchanged by modifying $S$ on a null set.

Let $\mathcal C_S$ consist of the real even Schwartz functions $H$ satisfying
\[
 H\le0\ \text{on }\om^c,\qquad \widehat H\ge0,\qquad \widehat H(0)>0.
\]
Define the packing bound by
\[
 \Delta_{\rm LP}(S)=\inf_{H\in\mathcal C_S}\frac{H(0)}{\widehat H(0)}.
\]
For a centrally symmetric convex body of volume one this is the translative packing program of Cohn and Elkies \cite[Appendix B]{CE} in the Schwartz class, applied with exclusion body $S-S$. For general measurable $S$ the sign condition expresses the same pairwise exclusion up to null sets.

\begin{proposition}\label{prop:sign}
For every measurable set $S$ of volume one,
\begin{equation}\label{eq:packing}
 \Fou(S,1)=\frac{1}{\Delta_{\rm LP}(S)},\qquad
 \Fou(S,\kappa)\le\frac{1}{\Delta_{\rm LP}(S)+q(\kappa)}
 \quad(\kappa\ge1),
\end{equation}
with $1/0=+\infty$. Moreover $\Fou(S,\kappa)\uparrow\Fou(S,1)$ as $\kappa\downarrow1$.
\end{proposition}

\begin{proof}
Every $P\in\PP_S$ satisfies the sign constraint, so $P(0)\ge\Delta_{\rm LP}(S)\dP(0)$. Since $\dP(0)\le1$, this proves the upper bound. For the reverse inequality at $\kappa=1$, the ratio is unchanged by multiplication by a positive scalar. We shall arrange that the positive part of a sign test has compact support inside $\om$.

Take $H\in\mathcal C_S$ and multiply it by $\eta(\cdot/R)$, where $\eta$ is the autocorrelation of a nonnegative, smooth, compactly supported function of unit $L^2$ norm. The product retains both signs by the convolution theorem. Its integral tends to $\widehat H(0)>0$, and its value at zero remains $H(0)$. Thus it suffices to consider compactly supported $H$.

Choose $\overline{\mathbb B(0,a)}\subset\om$ and $t>d/(2\pi a^2)$. Then
\[
 J(z)=(1-|z|^2/a^2)e^{-\pi t|z|^2},\qquad
 \widehat J(\xi)=t^{-d/2}e^{-\pi|\xi|^2/t}
 \left(1-\frac{d}{2\pi ta^2}+\frac{|\xi|^2}{t^2a^2}\right).
\]
For $\tau>0$ the function $H+\tau J$ is strictly negative on $\om^c$ and outside a large ball. The support of its positive part is a compact subset of $\om$. On this support $g_S$ has a strictly positive minimum, so a sufficiently small positive multiple of $H+\tau J$ belongs to $\PP_S$. Letting $\tau\downarrow0$ proves the equality. The monotone limit follows by taking the limit for each fixed $P$ before taking the supremum.
\end{proof}

To see directly why $\Delta_{\rm LP}(S)$ bounds packing density, let $X$ be a set of translation vectors with pairwise null overlaps of the translates of $S$. The set $X$ is separated since $\om$ contains a neighborhood of zero. By the truncation in the proof we may use a sign test $H$ supported in $\mathbb B(0,T)$. For $Y=X\cap Q_R(x)$ and $L=R+T$, Poisson summation gives
\[
 \frac{\widehat H(0)}{L^d}(\#Y)^2
 \le \frac1{L^d}\sum_{k\in\Z^d}\widehat H(k/L)
       \left|\sum_{y\in Y}e_{k/L}(y)\right|^2
 =\sum_{y,y'\in Y}H(y-y')\le H(0)\#Y .
\]
All nonzero period shifts vanish by the support condition. Letting $R\to\infty$ and then taking the infimum gives $D^+(X)\le\Delta_{\rm LP}(S)$, even for unbounded $S$.

A packing test can be scaled down freely at $\kappa=1$. For $\kappa>1$, scaling it down decreases the objective, so the height permitted by $g_S$ matters.

\subsection{An interval test}

\begin{lemma}[An interval test]\label{lem:triangle}
Write $T_L(z)=(L-|z|)_+$ on $\R$. If $g_S\ge cT_L$ for some $c,L>0$, then
\begin{equation}\label{eq:triangle}
 \Fou(S,\kappa)\ge\frac{cL^2}{cL+q(\kappa)}.
\end{equation}
If $(-L,L)\subset\om$, then $\Fou(S,1)\ge L$. In particular, if also $S$ lies in an interval of length $L$ up to a null set, then $\DD_S(1)=L$.
\end{lemma}

\begin{proof}
Take $0\le u_j\le1$ in $C_c^\infty(0,L)$ tending to $\one_{(0,L)}$ in $L^2$. With $\widetilde u_j(z)=u_j(-z)$, the tests $c\,u_j*\widetilde u_j$ are bounded by $cT_L$, and their Fourier transforms are $c|\widehat u_j|^2$. Their values at zero tend to $cL$ and their integrals to $cL^2$. For the sign program take $c=1$ and use Proposition~\ref{prop:sign}. In the last case extend functions by zero to the enclosing interval. Parseval's identity gives tight sampling on $L^{-1}\Z$ with weights $1/L$.
\end{proof}

\section{Bounds on the density}\label{sec:proof}

The Fourier lower bound depends on the overlap geometry of $S$. The BSS upper bound applies to every spectrum of the same volume. We first work at volume one.

\subsection{The Fourier LP}\label{sec:lower}

\begin{proof}[Proof of Theorem~\ref{thm:main}]
We derive \eqref{eq:feas} for the intensity of a law feasible for the full LP.
By Lemma~\ref{lem:continuous} we can first work with a single sampling measure
satisfying the frame bounds. We estimate the energy of a common synthesis
function on translates of $S$, then use Fourier positivity and stationarity to count sites.

\paragraph{Localization.}
Let $V_x=S-x$ and $U_\delta=\mathbb B(0,\delta)$. The same sampling bounds hold on each $V_x$. For any unit vector $f$ supported in $U_\delta$, Fubini and continuity of $g_S$ give
\begin{equation}\label{eq:loss}
 \int_S\norm{f-\one_{V_x}f}_2^2\dd x
 =\int_{U_\delta}|f(z)|^2(1-g_S(z))\dd z=o(1)
 \qquad(\delta\downarrow0),
\end{equation}
uniformly in $f$. Choose a ball $U$ about zero with $g_S\ge1/2$ there. For $h\in L^2(U)$ extend $h/g_S$ by zero. Since $h=\int_S\one_{V_x}h/g_S\dd x$, Cauchy--Schwarz and the upper bound on $V_x$ give
\begin{equation}\label{eq:local}
 \int|\widehat h|^2\dd\sigma\le
 B\int_S\left\|\one_{V_x}h/g_S\right\|_2^2\dd x
 =B\int_U |h|^2/g_S\le2B\|h\|_2^2.
\end{equation}
The argument for \eqref{eq:state} also gives $\sup_t\sigma(Q_1(t))\le C(S,B)$.

\paragraph{Energy on translates.}
Choose $\phi\in C_c^\infty(\mathbb B(0,1))$ with $\norm\phi_2=1$ and $\widehat\phi\ge0$. One can normalize the autocorrelation of a nonzero real bump in $\mathbb B(0,1/2)$. For $U_\delta\subset U$, put
\begin{align}
 f(y)&=\delta^{-d/2}\phi(y/\delta),&
 b(\xi)&=\df(\xi)=\delta^{d/2}\widehat\phi(\delta\xi),\label{eq:bump}\\
 m&=\int b^2\dd\sigma,&
 F(y)&=\int b(\xi)e_\xi(y)\dd\sigma(\xi).\label{eq:synth}
\end{align}
The profile $b$ is nonnegative. The integral defining $F$ converges absolutely by this mass bound and rapid decay. For fixed $\delta$ this also gives a uniform bound on $\norm F_\infty$.
On $V_x$, let $T_x^*:L^2(V_x)\to L^2(\sigma)$ be Fourier analysis and $T_x$ its adjoint. Then $T_x b=F|_{V_x}$, $\norm{T_x}\le\sqrt B$, and $L_x=T_xT_x^*$ satisfies $AI\le L_x\le BI$. Set $f_x=\one_{V_x}f$ and $a_x=T_x^*f_x$. The difference $f-f_x$ is supported in $U_\delta$ even though it need not be supported in $V_x$. Equations \eqref{eq:loss} and \eqref{eq:local} give
\begin{equation}\label{eq:bclose}
 \int_S\norm{a_x-b}_{L^2(\sigma)}^2\dd x
 \le 2B\int_S\norm{f_x-f}_2^2\dd x=o(1).
\end{equation}
By \eqref{eq:local}, $m\le2B$. It follows from \eqref{eq:bclose} and Cauchy--Schwarz that
\[
 \int_S\norm{a_x}_{L^2(\sigma)}^2\dd x=m+o(1),\qquad
 \int_S\norm{f_x}_2^2\dd x=1-o(1).
\]
Thus $A-o(1)\le m\le B+o(1)$ by the frame inequalities on $V_x$.

The operator inequality $(BI-L_x)(L_x-AI)\ge0$ yields
\[
 \norm{L_x f_x}_2^2\le (A+B)\norm{a_x}_{L^2(\sigma)}^2-AB\norm{f_x}_2^2.
\]
Since $L_x f_x=T_xa_x$, replacing $T_xa_x$ by $T_xb$ in the averaged squared norm costs $o(1)$ by \eqref{eq:bclose}. Hence
\begin{equation}\label{eq:energy}
 \int g_S|F|^2=\int_S\|T_x b\|_2^2\dd x
 \le(A+B)m-AB+o(1)\le(1+q(\kappa))m^2+o(1).
\end{equation}
The last inequality follows by completing the square, with remainder $((A+B)m-2AB)^2/(4AB)$.
Finally $\int F\overline f=m$ by \eqref{eq:synth}. Since $f$ is a unit vector supported on $U_\delta$, we have
\begin{equation}\label{eq:central}
 \int_{U_\delta}|F|^2\ge m^2.
\end{equation}
For $P\in\PP_S$, the infimum of $g_S-P$ on $U_\delta$ is $1-P(0)+o(1)$. Subtracting this central contribution from \eqref{eq:energy} gives
\begin{equation}\label{eq:minor}
 \int P|F|^2\le\bigl(P(0)+q(\kappa)\bigr)m^2+o(1).
\end{equation}
All errors are uniform in $\sigma$ for fixed $S,A,B,P$.

\paragraph{Counting by stationarity.}
By Theorem~\ref{thm:full} and Proposition~\ref{prop:uniform} it suffices to bound the intensity of any stationary admissible law of finite intensity. Take the upper bound one and the lower bound $1/\kappa$. Use the distinct positive atoms of each configuration, writing $w_\lambda=\sigma(\{\lambda\})$. The two Fourier signs and absolute convergence give
\begin{equation}\label{eq:diagonal}
 \int P|F|^2
 =\iint\dP(\xi-\zeta)b(\xi)b(\zeta)\dd\sigma(\xi)\dd\sigma(\zeta)
 \ge \dP(0)\sum_{\lambda\in\Lambda}w_\lambda^2 b(\lambda)^2.
\end{equation}
Since $m=\sum_\lambda w_\lambda b(\lambda)^2$, Cauchy--Schwarz yields
\[
 m^2\le\left(\sum_\lambda w_\lambda^2b(\lambda)^2\right)
                   \left(\sum_\lambda b(\lambda)^2\right).
\]
Combining \eqref{eq:diagonal} with \eqref{eq:minor} and $m\ge 1/(2\kappa)$ for sufficiently small $\delta$ gives
\[
          \sum_\lambda b(\lambda)^2
             \ge\frac{\dP(0)}{P(0)+q(\kappa)+o(1)} .
\]
By stationarity the expectation on the left is $I_+\int b^2=I_+$, since $\|f\|_2=1$.
Letting $\delta\downarrow0$ and using $I_+\le I(\Pi)$ gives
\[
 \dP(0)\le I(\Pi)\bigl(P(0)+q(\kappa)\bigr)\qquad(P\in\PP_S).
\]
Thus $r=I(\Pi)$ is feasible for \eqref{eq:feas}. Together with \eqref{eq:defect}
this gives $I(\Pi)\ge\max\{1,\Fou(S,\kappa)\}$. Taking the infimum over $\Pi$
and applying \eqref{eq:uniform} gives \eqref{eq:main} with the claimed uniformity.
\end{proof}

\begin{corollary}[Stability at critical density]\label{cor:critical}
If the lower density is one, then
\begin{equation}\label{eq:crit}
 q(\kappa)\ge \EE(S):=\sup_{P\in\PP_S}\bigl(\dP(0)-P(0)\bigr),
 \qquad
 \kappa\ge\left(\sqrt{1+\EE(S)}+\sqrt{\EE(S)}\right)^2.
\end{equation}
These estimates apply in particular to every weighted exponential Riesz basis with Riesz bounds $A,B$ in the squared norm convention.
\end{corollary}

\begin{proof}
The first assertion follows from \eqref{eq:main}. Since a test can be scaled down arbitrarily, $\EE(S)\ge0$. Inverting $q$ on $[1,\infty)$ gives the second inequality.

Every weighted Riesz basis has density one by Lemma~\ref{lem:upper} and Theorem~\ref{thm:full}, and its synthesis and analysis bounds coincide.
\end{proof}

For general $S$, put $a=|S|^{1/d}$ and $S_0=a^{-1}S$. The pushforward of $\sigma$ by $\xi\mapsto a\xi$, multiplied by $a^d$, has the same bounds on $S_0$. This follows by applying \eqref{eq:frame} to $f(y)=h(y/a)$. Consequently
\begin{equation}\label{eq:scaling}
 \frac{D^-(\supp\sigma)}{|S|}\ge \max\{1,\Fou(S_0,\kappa)\}.
\end{equation}
The program is invariant under translating $S$ and under volume-preserving linear maps, by a change of variables in \eqref{eq:tests}.

\subsection{The window LP}\label{sec:windows}

Allow the center $x$ to have any probability distribution $\nu$ on the set $S^{(1)}$ of density-one points of $S$. Replace $P\le g_S$ in \eqref{eq:tests} by the almost everywhere inequality
\begin{equation}\label{eq:window}
 P(z)\le G_\nu(z):=\tfrac12\int \big(\chi(x+z)+\chi(x-z)\big)\dd\nu(x).
\end{equation}
The window LP imposes the constraints in \eqref{eq:feas} for every admissible pair
$(P,\nu)$. Uniform centers $\dd\nu=\chi\dd x$ give $G_\nu=g_S$ and recover the
Fourier LP.

The proof of Theorem~\ref{thm:main} integrates the energy on $S-x$ over $x\in S$ with uniform weight. An isolated component of small volume receives little weight, even if it accounts for a large set of displacements. This suggests choosing the distribution of $x$ as part of the optimization.
Take a Borel representative of $S$ in \eqref{eq:window}. Changing it on a null set changes $G_\nu$ only on a null set by Fubini. Since $\int G_\nu=1$, the same integral bound holds for its minorants. Explicitly,
\begin{equation}\label{eq:wl}
 \Win(S,\kappa)=\sup_{P,\nu}\frac{\dP(0)}{P(0)+q(\kappa)},
\end{equation}
where $\nu$ is a probability on the density-one points of $S$ and $P$ satisfies \eqref{eq:window} almost everywhere, with all other conditions of \eqref{eq:tests} unchanged.

\begin{theorem}[Window LP bound]\label{thm:window}
Under the hypotheses of Theorem~\ref{thm:main},
\[
 D^-(\supp\sigma)\ge\max\{1,\Win(S,\kappa)\},\qquad
 \Fou(S,\kappa)\le\Win(S,\kappa)\le
        \frac{1}{\Delta_{\rm LP}(S)+q(\kappa)}.
\]
Consequently \eqref{eq:hierarchy} holds, with $\Win(S,1)=\Fou(S,1)$ at isometry.
\end{theorem}
\begin{proof}
The uniform probability $\dd\nu=\chi\dd x$ gives $G_\nu=g_S$. Fix any admissible $\nu$. The density-one property and dominated convergence give
\[
 \int_{U_\delta}\!\!\left(1-\int\chi(x+z)\dd\nu(x)\right)\dd z
   =o(|U_\delta|),\qquad
 \int_{U_\delta}(1-G_\nu)\dd z=o(|U_\delta|).
\]
The first estimate and $\norm f_\infty^2=O(\delta^{-d})$ for \eqref{eq:bump} prove \eqref{eq:loss} with $\dd\nu(x)$ in place of $\dd x$ on $S$. Retain the local Fourier bound \eqref{eq:local} from the uniform case. Repeating the argument for \eqref{eq:energy} then gives
\[
 \int G_\nu|F|^2\le(1+q(\kappa))m^2+o(1).
\]
Here $|F|^2$ is even because $b$ is real, which permits the symmetrization in \eqref{eq:window}.

For the central subtraction we have
\[
 \norm F_\infty\le\int b\dd\sigma
 \le C_N\delta^{d/2}\sum_{j\in\Z^d}(1+\delta|j|)^{-N}
 =O(\delta^{-d/2})\qquad(N>d),
\]
by the uniform unit-cube mass bound. It follows that
$\int_{U_\delta}(1-G_\nu)|F|^2=o(1)$. Also $\int_{U_\delta}|F|^2=O(1)$. Continuity of $P$ and \eqref{eq:central} therefore imply
\[
 \int_{U_\delta}(G_\nu-P)|F|^2
 =(1-P(0))\int_{U_\delta}|F|^2+o(1)
 \ge(1-P(0))m^2+o(1),
\]
where $P(0)\le1$ since $G_\nu\le1$ almost everywhere. This proves \eqref{eq:minor}. The counting argument is unchanged.

It remains to check the packing sign, including at possible isolated zeros of $g_S$. If $g_S(z_0)=0$ and $x\in S^{(1)}$, then $x+z_0$ and $x-z_0$ are density-zero points of $S$. Indeed, the sets $S$ and $S\mp z_0$ are disjoint up to a null set, and $S$ has density one at $x$. Averaging \eqref{eq:window} over balls shrinking to $z_0$ and applying dominated convergence shows that the averages of $G_\nu$ tend to zero. Hence $P(z_0)\le0$ by continuity. As in Proposition~\ref{prop:sign}, $P(0)\ge\Delta_{\rm LP}(S)\dP(0)$ and $\dP(0)\le1$. This proves the remaining assertions.
\end{proof}

\begin{remark}[A short distant band]
For $2/3<b<1$ put $E_b=[0,b]\cup[3b-1,2b]$. If $2(1-b)\le q=q(\kappa)$, then
\[
 \Fou(E_b,\kappa)\le\frac{1+2(1-b)}{1+q},\qquad
 \Win(E_b,\kappa)\ge\frac{2b}{1+3q}.
\]
Indeed Poisson summation gives $\dP(0)\le\sum_{k\in\Z}P(k)\le P(0)+2(1-b)$, since only $\pm1$ give nonzero integer shifts with positive overlap. Maximize the quotient over $0<P(0)\le1$. For the other bound put equal mass at $\delta,b-\delta,2b-\delta$, where $0<\delta<1-b$. With $a=b-\delta$, two of the six translates in \eqref{eq:window} cover $[0,a]$ and one covers $[a,2a]$. Thus $G_\nu(z)\ge(1-|z|/(2a))_+/3$. Use the smooth autocorrelations of Lemma~\ref{lem:triangle} and let $\delta\downarrow0$. For $1<\kappa<3$ the two estimates lie on opposite sides of one as $b\uparrow1$.
\end{remark}

\subsection{The BSS upper bound}\label{sec:bss}

\begin{proposition}[BSS upper bound]\label{prop:bss}
For every measurable $S\subset\R^d$ with $0<|S|<\infty$ and every $\kappa>1$,
\begin{equation}\label{eq:bssdensity}
 \frac{\DD_S(\kappa)}{|S|}\le
 \left(\frac{\sqrt\kappa+1}{\sqrt\kappa-1}\right)^2 .
\end{equation}
\end{proposition}
\begin{proof}
Set $b=((\sqrt\kappa+1)/(\sqrt\kappa-1))^2$. Let $E=\bigcup_{j\in J}(hj+C)$ with $C=[0,h)^d$, $J\subset\{0,\ldots,M-1\}^d$ and $n=\#J$. The $M^d$ vectors $v_k=M^{-d/2}(e^{2\pi i k\cdot j/M})_{j\in J}$, $k\in\{0,\ldots,M-1\}^d$, form a Parseval frame in $\C^n$ by Fourier orthogonality. By BSS \cite[Theorem~3.1]{BSS} in the complex Parseval case \cite[Theorem~3.1]{BSU}, there is a set $K$ of at most $\lceil bn\rceil$ indices with weights $s_k>0$ such that
\begin{equation}\label{eq:BSS}
 \|u\|^2\le\sum_{k\in K}s_k|\ip u{v_k}|^2
 \le\left(\frac{\sqrt b+1}{\sqrt b-1}\right)^2\|u\|^2
 =\kappa\|u\|^2.
\end{equation}
For $f\in L^2(E)$ put $u(x)=(f(x+hj))_{j\in J}$. Splitting the integral over cells and applying Parseval on $C$ to $\ip{u(x)}{v_k} e^{-2\pi i k\cdot x/(Mh)}$ gives
\[
 \sum_{\ell\in\Z^d}|\df((\ell+k/M)/h)|^2
 =(Mh)^d\int_C|\ip{u(x)}{v_k}|^2\dd x.
\]
Thus $(\Z^d+k/M)/h$, $k\in K$, with weights $s_k/(Mh)^d$, give bounds $1,\kappa$. Their density is $h^d\#K\le b|E|+h^d$. Subdividing the same cells lets $h\downarrow0$, giving $\DD_E(\kappa)\le b|E|$.

For general $S$ take finite grid unions $E_j$ with $|E_j\mathbin{\triangle} S|\to0$ by regularity. The sets $E_j^0=|E_j|^{-1/d}E_j$ belong to $\UU_d$. Proposition~\ref{prop:approx} and Corollary~\ref{cor:continuity} give
\begin{equation}\label{eq:gridupper}
 \DD_S(\kappa)\le\liminf_j |E_j|\,\DD_{E_j^0}(\kappa)
 \le |S|\sup_{E\in\UU_d}\DD_E(\kappa)\le b|S|.\qedhere
\end{equation}
\end{proof}

\section{The interval case}\label{sec:bands}

Normalize the total length to one and write
\[
 S_{a,h}=[0,a]\cup[a+h,1+h],\qquad 0<a<1,\quad h\ge0 .
\]
We reserve $S_h$ for the equal-length case $a=1/2$. The two basis questions in \eqref{eq:orth} and \eqref{eq:riesziff} have classical answers on these sets. How much redundancy can one remove by relaxing the requirement of isometry?

\paragraph{Orthogonality.}
By {\L}aba's classification \cite[Theorem~1.1]{Laba}, $S_{a,h}$ admits an exponential orthonormal basis precisely when
\[
 h\in\Z\qquad\text{or}\qquad a=1/2\ \text{ and }\ 2h\in\Z .
\]
For equal lengths the interval at $h=0$ and the two bands at $h=1/2$ have spectra $\Z$ and $2\Z+\{0,1/2\}$, respectively. Orthogonality fails for every intermediate gap.

\paragraph{Riesz bases.}
Kohlenberg's two-channel interpolation formula \cite{Kohlenberg} treats equal lengths by sampling on two shifted lattices. Bezuglaya and Katsnelson \cite{BK} treated multiband sets made of cells of a common grid, including intervals with integer endpoints. Seip \cite[Section~2]{Seip} solved the two-interval problem without arithmetic restrictions by selecting frequencies from the Fourier lattice of the enclosing interval. Lyubarskii and Seip \cite[Sections~4--5]{LS} present both approaches. For other constructions see Avdonin, Bulanova and Moran \cite{ABM} on two-band interpolation and Kozma and Nitzan \cite{KN} on combining bases for finite unions.

More recent work asks which frequencies can be used. Belov and Mironov \cite{BM} give sufficient conditions close to necessity for a given system to be a Riesz basis and exhibit the extra-point effect when the bands are joined. For unequal lengths, Fu and Peng \cite{FP} construct disjoint frequency sets giving bases on the individual intervals and, together, on their union. For equal lengths, Frederick and Yacoubou Djima \cite[Section~2]{FYD} compute duals and Riesz bounds for two shifted lattices. Their two matrices allow us to identify the optimal shift.

\paragraph{From bases to density.}
In view of Theorem~\ref{thm:full}, existence gives $\DD_{S_{a,h}}(\kappa)=1$ for some finite $\kappa$, while failure of orthogonality gives $\DD_{S_{a,h}}(1)>1$. The value at isometry follows from an elementary interval test. Put $L=1+h$ and $b=\max\{a,1-a\}$. The positive displacements at which the overlap is nonzero form
\[
             (0,b)\cup(h,L).
\]
If $h<b$, this is $(0,L)$. The triangular test in Lemma~\ref{lem:triangle} and the tight frame obtained by zero extension to $[0,L]$ therefore give
\begin{equation}\label{eq:twoiso}
                    \DD_{S_{a,h}}(1)=1+h\qquad(0<h<b).
\end{equation}
For $S_h$ with $0<h\le1/4$, Theorem~\ref{thm:bands} says that this same density is necessary even after relaxing isometry to \emph{any} ratio below three. To prove this we first allow arbitrary frequencies and positive weights. Periodicity enters when we construct a basis attaining the threshold.

\subsection{The transfer LP}\label{sec:transfer}

We now use the frame bounds on translates of $S$ to recover the mixed terms
in $Q_\sigma$ on a target set $T$. The simplest example uses three pieces.

\begin{lemma}[Three pieces]\label{lem:three}
Let $T=X_1\sqcup X_2\sqcup X_3$ be a measurable partition up to null sets. Suppose every pair $X_i\cup X_j$, $i\ne j$, is contained in a translate of $S$ up to a null set. Then every measure satisfying \eqref{eq:frame} on $S$ satisfies
\begin{equation}\label{eq:transfer3}
 \frac{3A-B}{2}\norm f_2^2\le Q_\sigma(f)\le
 \frac{3B-A}{2}\norm f_2^2 \qquad(f\in L^2(T)).
\end{equation}
In particular, $\DD_S(\kappa)\ge |T|$ for $1\le\kappa<3$.
\end{lemma}
\begin{proof}
Put $f_i=\one_{X_i} f$. The sampling energies of all three $f_i$ are finite. Expanding each pair gives
\begin{equation}\label{eq:three}
 Q_\sigma(f)=\frac34\sum_{i<j}Q_\sigma(f_i+f_j)
             -\frac14\sum_{i<j}Q_\sigma(f_i-f_j).
\end{equation}
By disjointness both sums of squared norms equal $2\|f\|_2^2$. Use the lower bound for sums and the upper bound for differences, then reverse the choices. This proves \eqref{eq:transfer3}. For the normalized bounds put
\[
 \alpha=(3/\kappa-1)/2,\qquad \beta=(3-1/\kappa)/2 .
\]
When $\kappa<3$ we have $\alpha>0$. Every feasible stationary law on $S$ induces one on $T$ by $(\eta,\sigma)\mapsto(\eta,\sigma/\beta)$. Indeed Lemma~\ref{lem:continuous} gives the bounds almost surely, and the new upper bound implies \eqref{eq:state} on $T$. The map preserves stationarity and count intensity. By Theorem~\ref{thm:full},
\begin{equation}\label{eq:fulltransfer}
 \Full(S,\kappa)\ge\Full\left(T,\frac{3\kappa-1}{3-\kappa}\right)\ge |T|.\qedhere
\end{equation}
\end{proof}

The coefficients $3/4$ and $-1/4$ in \eqref{eq:three} can be found by linear programming.
We start from the frame constraints \eqref{eq:fullintro}. By Lemma~\ref{lem:continuous},
multiplying the sampling measure by $2\kappa/(\kappa+1)$ gives the bounds
$1\pm\epsilon$ on $S$ almost surely, where $\epsilon=(\kappa-1)/(\kappa+1)$.

Fix a measure $\sigma$ with these bounds. Let $T=\bigsqcup_{i=1}^m X_i$ be a measurable
partition with $0<|T|<\infty$, each piece contained in a translate of $S$ up to a null set.
For a unit vector $f\in L^2(T)$ put $f_i=f\one_{X_i}$ and $x_i=\|f_i\|_2^2$.
Each $f_i$ has finite sampling energy, so the error defines a real symmetric matrix $E$ by
\[
 u^{\mathsf T}Eu
 = Q_\sigma\left(\sum_i u_i f_i\right)-\sum_i x_i u_i^2
 \qquad(u\in\R^m).
\]
Call $v\in\R^m$ \emph{admissible} if the pieces with $v_i\ne0$ lie together in one
translate of $S$ up to a null set. Translation invariance then gives
$|v^{\mathsf T}Ev|\le\epsilon\sum_i x_i v_i^2$. We want to bound the error
$Q_\sigma(f)-1=\sum_{i,j}E_{ij}$ using only these inequalities and the facts that
$x_i\ge0$ and $\sum_i x_i=1$. For $\epsilon>0$ we therefore replace $E/\epsilon$
by a free symmetric matrix $M$ subject to the selected inequalities. This step
discards the requirement that $M$ and $x$ come from a common $\sigma$ and $f$.

\Needspace{13\baselineskip}
\begin{proposition}[The transfer LP]\label{prop:transfer}
Let $\mathcal V\subset\R^m$ be a finite set of admissible vectors for the partition of $T$.
Write $J_m$ for the all-ones matrix. With $M$ real symmetric and $x_i\ge0$
satisfying $\sum_i x_i=1$, define
\begin{equation}\label{eq:transferprimal}
 C_{\mathcal V}:=\Tran(\mathcal V)=\sup_{M,x}\sum_{i,j}M_{ij}
 \quad\text{subject to}\quad
 |v^{\mathsf T}Mv|\le\sum_i x_i v_i^2 \quad(v\in\mathcal V).
\end{equation}
Its dual minimizes $C$ over $p_v,n_v\ge0$ subject to
\begin{equation}\label{eq:transferlp}
 \sum_{v\in\mathcal V}(p_v-n_v)vv^{\mathsf T}=J_m,\qquad
 \sum_{v\in\mathcal V}(p_v+n_v)v_i^2\le C\quad(1\le i\le m).
\end{equation}
The two values agree, with $C_{\mathcal V}=+\infty$ if \eqref{eq:transferlp} is infeasible.

If $C_{\mathcal V}<\infty$, every measure $\sigma$ with bounds $1\pm\epsilon$ on $S$,
$0\le\epsilon<1$, satisfies
\[
 \big|Q_\sigma(f)-\|f\|_2^2\big|\le C_{\mathcal V}\epsilon\|f\|_2^2
 \qquad(f\in L^2(T)).
\]
In particular, for $\epsilon=(\kappa-1)/(\kappa+1)$ and $C_{\mathcal V}\epsilon<1$,
\begin{equation}\label{eq:transferbound}
 \Full(S,\kappa)\ge
 \Full\left(T,\frac{1+C_{\mathcal V}\epsilon}{1-C_{\mathcal V}\epsilon}\right)
 \ge |T|.
\end{equation}
\end{proposition}

\begin{proof}
Assign multipliers $p_v,n_v\ge0$ to the upper and lower bounds on $v^{\mathsf T}Mv$
and a multiplier $C$ to $\sum_i x_i=1$. The Lagrangian is
\[
 C+\sum_{i,j}M_{ij}\left(1-\sum_v(p_v-n_v)v_i v_j\right)
  +\sum_i x_i\left(\sum_v(p_v+n_v)v_i^2-C\right).
\]
Its supremum over symmetric $M$ and $x\ge0$ is finite precisely under
\eqref{eq:transferlp}, in which case it equals $C$. Since $M=0$ and $x_i=1/m$
are feasible, finite-dimensional linear programming duality gives the claim.

For finite $C_{\mathcal V}$ take an optimal dual solution and a unit vector $f$.
Applying \eqref{eq:transferlp} to the error matrix $E$ gives
\[
 |Q_\sigma(f)-1|
 =\left|\sum_v(p_v-n_v)v^{\mathsf T}Ev\right|
 \le\epsilon\sum_i x_i\sum_v(p_v+n_v)v_i^2
 \le\epsilon C_{\mathcal V}.
\]
This includes $\epsilon=0$. Homogeneity gives the bound for all $f$.

For a feasible law on $S$, divide the rescaled measure above by
$1+C_{\mathcal V}\epsilon$ to normalize the upper bound on $T$ to one.
As in \eqref{eq:fulltransfer}, rescaling preserves stationarity and count intensity.
Theorem~\ref{thm:full} now gives \eqref{eq:transferbound}.
\end{proof}

For $e_i\pm e_j$ in $\R^3$ with $i<j$, give the sums and differences signed
coefficients $a$ and $b$, respectively. The diagonal and off-diagonal entries in
\eqref{eq:transferlp} give $2(a+b)=1$ and $a-b=1$, hence $a=3/4$ and $b=-1/4$
as in \eqref{eq:three}. The cost $2$ is optimal for these six tests since
$x_i=1/3$ and $M=(J_3-I_3)/3$ attain $2$ in \eqref{eq:transferprimal}.
Thus $\Tran(\mathcal V)=2$ and \eqref{eq:transferbound} recovers
\eqref{eq:fulltransfer} for $\kappa<3$.

\subsection{Filling the gap}\label{sec:filling}

We choose three pieces so that each pair fits in a translate of $S_{a,h}$.
The length of the third piece gives a lower bound on the excess density.

\begin{theorem}[Two intervals of arbitrary lengths]\label{thm:unequal}
Put $\ell=\min\{a,1-a\}$. For $0<h<\ell$ and $1\le\kappa<3$,
\begin{equation}\label{eq:unequal}
         1+\min\{h,\ell-h\}\le\DD_{S_{a,h}}(\kappa)\le 1+h .
\end{equation}
In particular, if $0<h\le\ell/2$, the minimum is $1+h$ throughout this range of ratios.
\end{theorem}
\begin{proof}
Write $t=\ell/2$, $s=a+h$ and $L=1+h$. Work with half-open intervals. Let $X_2$ consist of the rightmost segment of length $t$ in each component and put
\[
     X_2=[a-t,a)\cup[L-t,L),\qquad X_1=S_{a,h}\setminus X_2.
\]
Since each component has length at least $2t$, we have $X_1\subset S_{a,h}-t$ and $X_2\subset S_{a,h}+t$. The two shifts cover a common part of the gap,
\[
 X_3=[a,s)\cap(S_{a,h}-t)\cap(S_{a,h}+t)
     =[\max\{a,s-t\},\min\{s,a+t\}).
\]
Thus $X_1\cup X_2=S_{a,h}$ and each pair involving $X_3$ is covered by one shift. Since $|X_3|=\min\{h,\ell-h\}$, Lemma~\ref{lem:three} applied to $T=S_{a,h}\cup X_3$ gives the lower bound. Zero extension to $[0,L)$ gives a tight frame on $L^{-1}\Z$ with weights $1/L$. Shifting it uniformly over one period gives a feasible stationary law of intensity $L$.
\end{proof}

For equal lengths $X_1$ and $X_2$ are the left and right halves of the bands. Thus
\begin{equation}\label{eq:gapfill}
 \DD_{S_h}(\kappa)\ge 1+\min\{h,1/2-h\}
       \quad (0<h<1/2,\ 1\le\kappa<3).
\end{equation}
For $h\le1/4$ this proves the first line of \eqref{eq:curve}. For $1/4<h<1/2$ even the partial filling excludes critical density below three.

\begin{figure}[!htb]
\centering
\begin{tikzpicture}[font=\footnotesize]
\begin{scope}[x=0.95cm,y=1cm]
 \node[font=\small\bfseries,slate] at (2.15,3.70) {The three pair tests};
 \foreach \x in {0,1,2,3,4,5}
  {\draw[slate!22,densely dotted] (\x,.20)--(\x,3.10);}
 \foreach \y/\lab in {2.88/{S_*},2.13/{S_*-t},1.38/{S_*+t},.63/{T}}
  {\node[anchor=east] at (-.10,\y) {$\lab$};
   \draw[slate!20] (0,\y)--(5,\y);}
 \foreach \x in {0,3}{
  \foreach \y in {2.88,2.13,.63}{
   \fill[marine!87] (\x,\y-.207) rectangle (\x+.994,\y+.207);
   \node[white] at (\x+.5,\y) {$X_1$};}}
 \foreach \x in {1,4}{
  \foreach \y in {2.88,1.38,.63}{
   \fill[slate!88] (\x,\y-.207) rectangle (\x+.994,\y+.207);
   \node[white] at (\x+.5,\y) {$X_2$};}}
 \foreach \y in {2.13,1.38,.63}{
   \fill[oxide!90] (2,\y-.207) rectangle (2.994,\y+.207);
   \node[white] at (2.5,\y) {$X_3$};}
 \foreach \x/\lab in {0/0,1/{1/4},2/{1/2},3/{3/4},4/1,5/{5/4}}
  {\node at (\x,-.01) {$\lab$};}
\end{scope}
\begin{scope}[xshift=6.65cm,x=1.76cm,y=1cm]
 \node[font=\small\bfseries,slate] at (1.55,3.70) {Minimum density on $S_*$};
 \draw[slate!18] (0,2.88)--(3.13,2.88);
 \draw[slate!18] (0,.63)--(3.13,.63);
 \draw[slate!70,->] (0,.25)--(3.32,.25) node[right] {$\kappa$};
 \draw[slate!70] (0,.25)--(0,3.14);
 \foreach \x in {0,1,2,3}{
  \draw[slate!70] (\x,.25)--(\x,.17);
  \node at (\x,-.01) {\pgfmathparse{int(\x+1)}\pgfmathresult};}
 \node[left] at (0,.63) {$1$};
 \node[left] at (0,2.88) {$5/4$};
 \draw[slate!45,densely dashed] (2,.25)--(2,2.88);
 \draw[marine,line width=1.4pt] (0,2.88)--(2,2.88);
 \draw[marine,line width=1.4pt,->] (2,.63)--(3.18,.63);
 \fill[marine] (0,2.88) circle (2.1pt);
 \draw[marine,line width=1.05pt,fill=white] (2,2.88) circle (2.45pt);
 \fill[marine] (2,.63) circle (2.55pt);
 \node[marine] at (1,2.52) {Tight lattice frame};
 \node[marine] at (2.62,1) {Riesz basis};
 \node[oxide,anchor=east] at (1.92,1.70) {Jump of $1/4$};
\end{scope}
\end{tikzpicture}
\caption{The spectrum $S_*$ with $t=1/4$. On the left each row is restricted to $T=[0,5/4)$. The shifted spectra cover the missing piece $X_3$ together with $X_1$ or $X_2$. On the right the filled point at $\kappa=3$ marks the density attained by the two-coset basis.}
\label{fig:curve}
\end{figure}
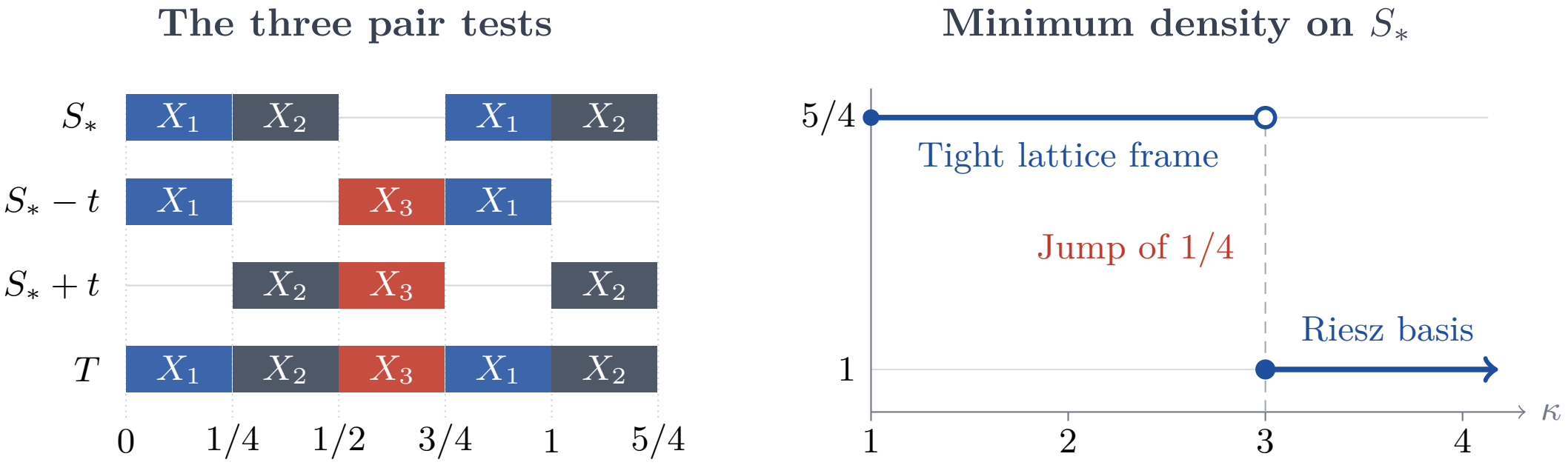

\subsection{Finite dual certificates}\label{sec:finitecert}
A solution of the transfer LP combines the pieces of every $f\in L^2(T)$
using the same coefficients. A finite certificate for the full LP in
\eqref{eq:pointdual} must also specify the individual functions to test.
Their number depends on the desired accuracy.

\begin{proposition}\label{prop:cert}
Let $0<h<\ell$ and $1\le\kappa<3$. For $S=S_{a,h}$ there are explicit finite certificates $D_R$ in \eqref{eq:pointdual} with
\begin{equation}\label{eq:dualrate}
 \inf_{Z\in\mathcal X_S}D_R(Z)\ge
 1+\min\{h,\ell-h\}-O_{S,\kappa}\big(\log(2+R)/R\big).
\end{equation}
For $h\le\ell/2$ their values converge to $L$. No finite list attains $L$ when $\kappa>1$, even with arbitrary $L^2$ tests. At $\kappa=1$ the same holds for bounded tests.
\end{proposition}

\begin{proof}
Use $T$ from Theorem~\ref{thm:unequal} and the bounds $\alpha,\beta$ from Lemma~\ref{lem:three}. For a unit vector $u\in L^2(T)$ put $u_i=\one_{X_i}u$ and $d_{ij}=\|u_i\|^2+\|u_j\|^2$. Translate $(u_i\pm u_j)/\sqrt{d_{ij}}$ back to $S$ to obtain $f_{ij}^\pm$, skipping zero denominators. Set $w_{ij}^+=3d_{ij}/4$ and $w_{ij}^-=d_{ij}/4$. For every configuration,
\begin{equation}\label{eq:pull}
 \operatorname{dist}\big(Q_\sigma(u),[\alpha,\beta]\big)^2
 \le P_u(Z):=2\sum_{i<j,\,\pm}w_{ij}^\pm v_{f_{ij}^\pm}(Z).
\end{equation}
Indeed project each normalized energy in \eqref{eq:three} onto $[1/\kappa,1]$. The signed combination then lies in $[\alpha,\beta]$. Cauchy--Schwarz gives \eqref{eq:pull} since the absolute weights sum to two. Appendix~\ref{app:cert} converts this comparison into \eqref{eq:dualrate} by counting Fourier modes on $T$. On the plateau, the tight lattice gives the opposite bound $L$ by integration.

For non-attainment fix a finite expression $D$ in \eqref{eq:pointdual}. Set $p=L-\delta$ for $0<\delta<\min(h,L/2)$ and $c=(1+1/\kappa)/2$. Shift $p^{-1}\Z$ by $s$ uniform on $[0,1/p)$ and give every site weight $c/p$. This law is stationary on $\mathcal X_S$ since $p>1$ and each unit interval has mass at most two. Periodization with period $p$ gives, for each unit $f\in L^2(S)$,
\[
 Q_{\sigma_s}(f)=c\left(1+2\Re\left[e^{-2\pi isp}
 \int_0^\delta f(x+p)\overline{f(x)}\dd x\right]\right).
\]
The error from $c$ tends uniformly in $s$ to zero by absolute continuity of the $L^2$ mass at the endpoints. For $\kappa>1$, all finitely many penalties vanish for small $\delta$. The translation differences have mean zero, so $\inf D\le\E D=p<L$. For $\kappa=1$ and bounded tests the squared errors are $O_D(\delta^2)$, again giving $\E D<L$. In fact $e_s(\one_{[0,\delta)}-\one_{[p,L)})$ has zero samples on the shifted lattice.
\end{proof}

\begin{remark}
For $0<h\le\ell/2$ and $1<\kappa<3$ the six vectors in the transfer LP give the
exact density $L$. Theorem~\ref{thm:full} gives a minimizing stationary law.
Yet Proposition~\ref{prop:cert} shows that the pointwise dual of the full LP
requires a limit of finite certificates to reach $L$.
\end{remark}

\subsection{An optimal basis on two frequency cosets}\label{sec:cosets}

For equal lengths the lower bound uses only the gap geometry. Periodicity enters in the construction that attains the threshold.
Up to a common translation, two distinct cosets of $2\Z$ have the form
\[
              \Lambda_u=2\Z+\{-u,u\},\qquad 0<u<1.
\]
Translating by $u$ gives the usual sampling sites $2\Z\cup 2(\Z+u)$ of the two-channel construction \cite{Kohlenberg,LS}. We record the dependence of the bounds on $u$ explicitly, starting from the matrices of \cite[Propositions~2--3]{FYD}.

\begin{proof}[Proof of Theorem~\ref{thm:bands}(ii)--(iii)]
For $0<h<1/2$ each $x\in[0,1/2)$ represents two points of $S_h$ modulo $1/2$, up to endpoints. They are $x$ and $x+\Delta(x)$, where
\[
 \Delta(x)=
 \begin{cases}
 1,&0\le x<h,\\
 1/2,&h\le x<1/2 .
 \end{cases}
\]
The second points sweep out $[1,1+h)$ and $[1/2+h,1)$, respectively. Thus $F(x)=(f(x),f(x+\Delta(x)))^{\mathsf T}$ identifies $L^2(S_h)$ isometrically with $L^2([0,1/2),\C^2)$.

Since $2\Delta(x)$ is an integer, the samples at $2n+v$, $v=\pm u$, are the Fourier coefficients on $[0,1/2)$ of
\[
       e^{-2\pi ivx}\big(f(x)+e^{-2\pi iv\Delta(x)}f(x+\Delta(x))\big)
\]
with unnormalized exponentials. Parseval gives
\begin{equation}\label{eq:twofibres}
 \sum_{\lambda\in\Lambda_u}|\df(\lambda)|^2
  =\frac12\int_0^{1/2}\|M_{\Delta(x)}F(x)\|^2\dd x,\qquad
 M_\delta=\begin{pmatrix}1&e^{2\pi iu\delta}\\1&e^{-2\pi iu\delta}\end{pmatrix}.
\end{equation}
The matrix $\tfrac12 M_\delta^*M_\delta$ has diagonal entries one and off-diagonal entries $\cos(2\pi u\delta)$. Both values of $\Delta$ occur on sets of positive measure. Testing on an eigenvector supported on either set gives the exact bounds
\begin{equation}\label{eq:shift}
 A(u)=1-c(u),\qquad B(u)=1+c(u),\qquad
 c(u)=\max\{|\cos(\pi u)|,|\cos(2\pi u)|\}.
\end{equation}
If $c(u)<1$, both matrices are invertible and the two Fourier series maps are onto. Thus analysis is an isomorphism onto $\ell^2(\Lambda_u)$.

To balance the two bounds put $z=|\cos(\pi u)|$. Then $c(u)=\max\{z,|2z^2-1|\}$. If $z<1/2$ the second term exceeds $1/2$, and if $z>1/2$ the first does. The minimum $1/2$ is attained precisely at $u=1/3,2/3$, which give translates of one another. In particular $2\Z+\{-1/3,1/3\}$ gives bounds $1/2,3/2$ independently of $h$.

This basis has density one, so $\DD_{S_h}(\kappa)=1$ for $\kappa\ge3$. Optimality among \emph{all} weighted bases follows from \eqref{eq:gapfill} and \eqref{eq:weightediff}. In the notation of Section~\ref{sec:ratios},
\begin{equation}\label{eq:optthree}
              \kappa_w(S_h)=\kappa_u(S_h)=3\qquad(0<h<1/2).\qedhere
\end{equation}
\end{proof}

For every $0<h<1/2$ the density has a downward jump at three. For $h\le1/4$ the jump is exactly $h$. As $h\downarrow0$ the jump tends to zero, yet the optimal ratio stays equal to three and becomes one on the limiting interval.

\begin{remark}[Transfer on two intervals]
For $0<h<1/2$, adding the four interval overlaps and comparing at
$0,h,1/2,1/2+h,L$ gives $g_{S_h}\ge\frac{1-2h}{1+2h}T_L$ with $L=1+h$.
This yields a Fourier test by Lemma~\ref{lem:triangle}. At isometry the same lemma,
\eqref{eq:twoiso} and Proposition~\ref{prop:sign} give
$\Fou(S_h,1)=L$ and $\Delta_{\rm LP}(S_h)=1/L$.
For $0<h\le1/4$ and $1<\kappa<3$, Theorem~\ref{thm:window} gives
\begin{equation}\label{eq:intervalcomparison}
 \max\{1,\Win(S_h,\kappa)\}
 \le\max\{1,(L^{-1}+q(\kappa))^{-1}\}<L=\Full(S_h,\kappa).
\end{equation}
Here the transfer LP with the six tests of Section~\ref{sec:transfer} gives
the sharp density $L$ throughout the plateau, while even the window LP falls
strictly below $L$ as soon as $\kappa>1$.
\end{remark}

\paragraph{Uniform bounds for every gap.}
We now answer the uniformity question of Kozma, Nitzan and Olevskii \cite[p.~2013]{KNO} for intervals of equal length. Write $1/2+h=m/2+r$ with $m\ge1$ an integer and $0\le r<1/2$. In \eqref{eq:twofibres} the displacements are $(m+1)/2$ on $[0,r)$ and $m/2$ on $[r,1/2)$. For $u=1/(2m+1)$ we have
\[
       |\cos(\pi m u)|=|\cos(\pi(m+1)u)|=\sin\frac{\pi}{4m+2}\le\frac12 .
\]
Thus $1/2,3/2$ are valid bounds for every gap, proving Theorem~\ref{thm:bands}(i). If $r=0$, the single displacement also permits $u=1/(2m)$, which gives an orthonormal basis in agreement with \cite{Laba}.

\paragraph{Two normalizations of the symmetric constant.}
For an unweighted basis with optimal squared-norm bounds $A_\Lambda,B_\Lambda$, the least constant in \cite[(1.1)]{KNO} is
\[
 K(\Lambda)=\max\{A_\Lambda^{-1},B_\Lambda\}.
\]
Multiplying every exponential by the same $t>0$ instead gives
\[
 K_t(\Lambda)=\max\{(t^2A_\Lambda)^{-1},t^2B_\Lambda\},\qquad
 \min_{t>0}K_t(\Lambda)=\sqrt{B_\Lambda/A_\Lambda}.
\]
The minimum occurs at $t=(A_\Lambda B_\Lambda)^{-1/4}$. Consequently, for $0<h<1/2$,
\begin{equation}\label{eq:symmetric}
 \min_{\Lambda}\min_{t>0} K_t(\Lambda)=\sqrt3,\qquad
 \sqrt3\le\inf_{\Lambda}K(\Lambda)\le2 ,
\end{equation}
where $\Lambda$ ranges over unweighted exponential Riesz bases on $S_h$. Indeed, the basis in part~(ii) gives $K_1=2$ and $K_{(4/3)^{1/4}}=\sqrt3$. The same common scaling gives $K_t\le\sqrt3$ for every gap by part~(i). The ratio alone leaves the optimal unscaled constant undetermined.

\subsection{Selecting frequencies from the enclosing interval}\label{sec:subgrid}

Seip's construction \cite[Section~2]{Seip} selects frequencies from $\Gamma_L=L^{-1}\Z$, where $L=1+h$. Kozma, Nitzan and Olevskii \cite[p.~2013]{KNO} observed that the bounds from the constructions they considered deteriorate as $h\downarrow0$. We show that this loss is unavoidable if one stays on $\Gamma_L$, even with arbitrary positive weights. Write $\DD^{\rm grid}_{S_{a,h}}$ for \eqref{eq:cost} restricted to subsets of $\Gamma_L$. A common translation of the grid makes no difference, by modulation.

\begin{proposition}[Omitting a Fourier frequency]\label{prop:subgrid}
Let $0<a<1$ and $0<h<1/2$. Every weighted frame on $S_{a,h}$ supported on a proper subset of $\Gamma_L$ satisfies
\begin{equation}\label{eq:gridratio}
                 B/A\ge \lfloor L/h\rfloor .
\end{equation}
For $h=1/m$ with $m\ge3$ an integer,
\begin{equation}\label{eq:gridcurve}
 \DD^{\rm grid}_{S_{a,h}}(\kappa)=
 \begin{cases}
   1+1/m,&1\le\kappa<m+1,\\
   1,&\kappa\ge m+1 .
 \end{cases}
\end{equation}
\end{proposition}

\begin{proof}
On the circle $\R/L\Z$ the set $S_{a,h}$ is a single arc of length one. The exponentials from $\Gamma_L$ are characters of this circle. The frame bounds thus hold on every arc of length one, since translation only changes phases. With unit weights a missing frequency $\lambda_0$ already gives $A\le h$. Indeed $f=e_{\lambda_0}\one_{S_{a,h}}$ has norm one, the full grid gives energy $L$ by Parseval, and the missing term alone contributes one. Thus every unweighted basis on this grid has $K\ge1/h$.

For arbitrary weights, partition the circle into $N=\lfloor L/h\rfloor\ge3$ equal arcs $I_j$. Each arc has length $L/N\ge h$, so omitting any one leaves a set contained in an arc of length one. On the orthonormal family
\[
                    u_j=(N/L)^{1/2}e_{\lambda_0}\one_{I_j},\qquad 1\le j\le N,
\]
let $H$ represent the sampling form on the circle, so $c^*Hc=Q_\sigma(\sum_j c_j u_j)$ with Fourier integrals over $[0,L)$. Every term is well defined by the upper estimate on individual arcs. Since $\lambda_0$ is missing, the sum of the $u_j$ has zero energy. Hence $H\one=0$ for the all-ones vector $\one$, and every principal submatrix obtained by deleting one row and the corresponding column lies between $AI$ and $BI$.

Averaging $H$ over simultaneous permutations of rows and columns preserves these constraints. The average has constant diagonal, constant off-diagonal entries and zero row sums, so it equals $\alpha(I-\one\one^*/N)$. Each deletion has eigenvalues $\alpha$ and $\alpha/N$. Consequently $A\le\alpha/N$ and $B\ge\alpha$, proving \eqref{eq:gridratio}.

If $h=1/m$, then $N=m+1$. Below this ratio every grid frequency is required, and the full grid gives a tight frame. At the threshold take the rational construction of \cite[Section~2]{Seip},
\[
             \Lambda=m\Z+\frac{m}{m+1}\{0,1,\ldots,m-1\}.
\]
Translate the arc to $[0,1)$ on the circle. Splitting this interval into $m$ equal cells, as in \eqref{eq:twofibres}, gives the matrix
\[
       M=(e^{2\pi i jk/(m+1)})_{0\le j,k<m}.
\]
Indeed, putting $\xi_k=mk/(m+1)$, we have
\[
           e_{mn+\xi_k}(x+j/m)=e_{mn}(x)e_{\xi_k}(x)M_{jk}.
\] Parseval on $[0,1/m)$ gives the squared synthesis bounds as the extreme eigenvalues of $M^*M/m$. Restoring the missing row $v$ of the first $m$ columns of the Fourier matrix of order $m+1$ gives
\[
             M^*M=(m+1)I-v^*v,\qquad \|v\|^2=m .
\]
Thus $M$ is invertible and the system is a basis with bounds $1/m$ and $(m+1)/m$. Its density is one, which is minimal by Theorem~\ref{thm:full}.
\end{proof}

For the example $S_*$ in \eqref{eq:first}, the two minima are
\begin{center}
\begin{tabular}{@{}lccc@{}}
\toprule
Allowed frequencies & $1\le\kappa<3$ & $3\le\kappa<5$ & $\kappa\ge5$\\
\midrule
Subsets of $\tfrac45\Z$ & $5/4$ & $5/4$ & $1$\\
Arbitrary frequencies & $5/4$ & $1$ & $1$\\
\bottomrule
\end{tabular}
\end{center}
The frequency difference $2/3$ in the optimal two-coset basis is absent from $\tfrac45\Z$. On this spectrum, selecting and reweighting the samples of the tight frame therefore costs an extra $1/4$ in density exactly for $3\le\kappa<5$.

\subsection{A partial curve beyond the plateau}\label{sec:partial}

Theorem~\ref{thm:bands}(iii) determines the curve up to $h=1/4$, and this boundary is sharp.
For $1/4<h<1/2$ write $\tau(h)=\inf\{\kappa\ge1:\DD_{S_h}(\kappa)<1+h\}$.
Then $\tau(h)>1$, and intermediate densities occur in the range
\begin{equation}\label{eq:partial}
           1<\DD_{S_h}(\kappa)<1+h\qquad(59/20\le\kappa<3).
\end{equation}

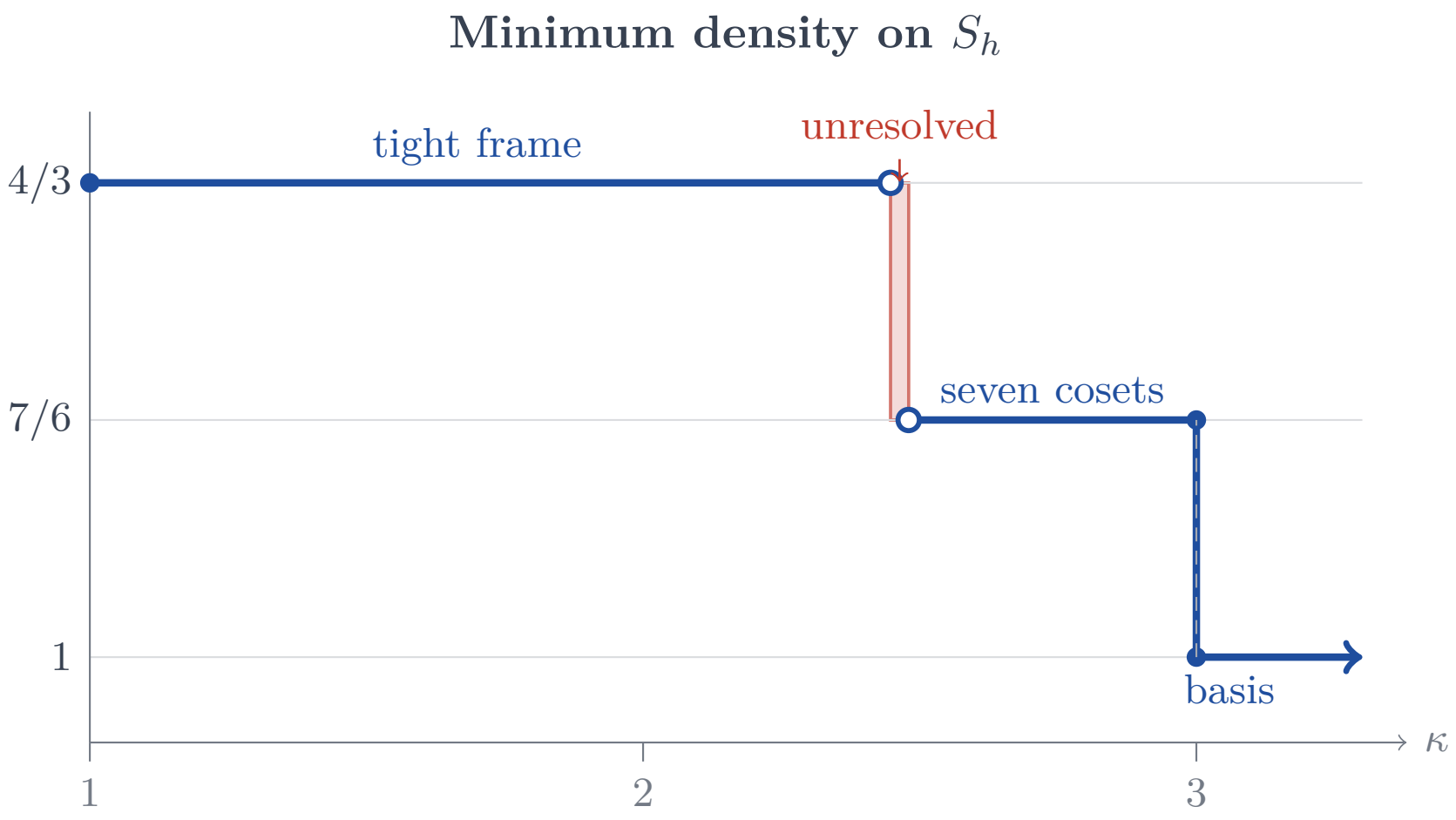
\begin{figure}[!htb]
\centering
\begin{tikzpicture}[font=\footnotesize]
\begin{scope}[x=4.2cm,y=1.8cm]
 \def\ks{2.4472136}
 \def\kt{2.48}
 \fill[oxide!18] (\ks,1) rectangle (\kt,2);
 \draw[oxide!70,line width=0.7pt] (\ks,1) rectangle (\kt,2);
 \draw[slate!18] (1,0)--(3.30,0);
 \draw[slate!18] (1,1)--(3.30,1);
 \draw[slate!18] (1,2)--(3.30,2);
 \node[left,slate] at (1,0) {$1$};
 \node[left,slate] at (1,1) {$7/6$};
 \node[left,slate] at (1,2) {$4/3$};
 \draw[slate!70,->] (1,-0.36)--(3.38,-0.36) node[right] {$\kappa$};
 \draw[slate!70] (1,-0.36)--(1,2.30);
 \foreach \x in {1,2,3} {\draw[slate!70] (\x,-0.36)--(\x,-0.44) node[below] {$\x$};}
 \draw[marine,line width=1.6pt] (1,2)--(\ks,2);
 \draw[marine,line width=1.6pt] (\kt,1)--(3,1);
 \draw[marine,line width=1.6pt] (3,1)--(3,0);
 \draw[marine,line width=1.6pt,->] (3,0)--(3.30,0);
 \fill[marine] (1,2) circle (2.1pt);
 \draw[marine,line width=1.1pt,fill=white] (\ks,2) circle (2.3pt);
 \draw[marine,line width=1.1pt,fill=white] (\kt,1) circle (2.3pt);
 \fill[marine] (3,1) circle (2.1pt) (3,0) circle (2.1pt);
 \draw[slate!45,densely dashed] (3,0)--(3,1);
 \node[font=\small\bfseries,slate] at (2.15,2.62) {Minimum density on $S_h$};
 \node[marine,above] at (1.70,2) {tight frame};
 \node[marine,above] at (2.74,1) {seven cosets};
 \node[marine,below] at (3.06,0) {basis};
 \node[oxide,anchor=south] at (2.4636,2.11) {unresolved};
 \draw[oxide,->,line width=0.5pt] (2.4636,2.10)--(2.4636,2.005);
\end{scope}
\end{tikzpicture}
\caption{Certified values of $\DD_{S_h}$ for $h=1/3$. The density is $4/3$ for $1\le\kappa<2+1/\sqrt5$, $7/6$ for $62/25\le\kappa<3$, and one for $\kappa\ge3$. The shaded strip marks the unresolved range $[2+1/\sqrt5,62/25)$, where the density lies strictly between $7/6$ and $4/3$.}
\label{fig:partial}
\end{figure}

\paragraph{Cyclic transfer.}
For $h=1/3$ the construction in the supplementary material partitions
$T=[0,4/3)$ into five pieces. Any three cyclically consecutive pieces fit
in a translate of $S_h$. Choose a finite list of nonzero vectors $v\in\R^3$
and take the five cyclic shifts of each $(v_0,v_1,v_2,0,0)$ as tests.
Averaging $p_v,n_v$ in \eqref{eq:transferlp} over shifts leaves $C$ unchanged.
Writing $c_v$ for the common signed coefficient of the five shifts gives the cyclic LP
\[
 \min \sum_v |c_v|\|v\|_2^2
 \qquad\text{subject to}\qquad
 \sum_v c_v\sum_{j=0}^{2-k} v_jv_{j+k}=1\quad(k=0,1,2).
\]
The equations correspond to cyclic distances zero, one and two. Each coordinate
sees every entry of $v$ once. Splitting $c_v$ into its positive and negative
parts therefore gives the cost $|c_v|\|v\|_2^2$. The supplementary material gives a finite list
and coefficients of cost $C=(7-\sqrt5)/2$.
By Proposition~\ref{prop:transfer}, the tight grid on $T$ is optimal whenever
$\kappa<(C+1)/(C-1)=2+1/\sqrt5$. The seven-coset construction in
Figure~\ref{fig:partial} gives the other bound, so
$2+1/\sqrt5\le\tau(1/3)\le62/25$. As $h\uparrow1/2$ the plateau collapses,
\begin{equation}\label{eq:tau}
   \tau(h)=1+\frac{\pi}{\log(1/(1-2h))}+O\!\left(\frac{1}{\log^2(1/(1-2h))}\right).
\end{equation}

The proofs of \eqref{eq:partial}--\eqref{eq:tau} combine the cyclic form of the transfer LP for the lower bounds with a singular Toeplitz compression for the upper bounds. The explicit certificates for $h=1/3$, together with the exact rational verification of every constant in them, are contained in the supplementary material. They were found by an AI system and then checked independently.

\section{The ball case}\label{sec:ball}

A ball $\mathbb B$ in dimension $d\ge2$ has no exponential Riesz basis \cite{OC,Wan}. Theorem~\ref{thm:full} therefore implies $\DD_{\mathbb B}(\kappa)>|\mathbb B|$ at every finite ratio. The size of the gap is a separate question. We first show why the volume bound from the transfer LP stops at critical density and then estimate the gap directly.

\subsection{The geometric limit of transfer}\label{sec:transferlimit}

Whenever $\Tran(\mathcal V)<\infty$, the $(i,j)$ entry of the matrix identity in \eqref{eq:transferlp} forces
some test vector to satisfy $v_i v_j\ne0$. Thus every pair of pieces occurs together
in at least one translate of $S$. With one translate chosen for each test, discard
the finitely many exceptional null sets. The remaining full-measure subset $T_0$ of $T$ satisfies
\[
                       T_0-T_0\subset S-S .
\]
If $S$ is a centrally symmetric convex body, the Brunn--Minkowski inequality on compact subsets of $T_0$ gives $2^d|T|\le |S-S|=2^d|S|$. Thus the volume of the transferred spectrum alone cannot give a positive excess on a ball.

The trace-density identity \eqref{eq:defect} offers another way to bound the density.
The lower frame bound controls the component of a coefficient vector
orthogonal to the synthesis kernel. We use the moving balls of Wan \cite{Wan}
to construct vectors with a large component in the kernel. The key geometric quantity is the smallest possible
overlap of the regions swept out by the moving boundaries, after weighting
the different directions.

\subsection{Moving balls}\label{sec:moving}

\begin{figure}[!htb]
\centering
\begin{tikzpicture}[font=\footnotesize]
 \begin{scope}[scale=2.04]
  \fill[oxide!23] (1.19,0) circle (1);
  \fill[marine!8] (.81,0) circle (1);
  \begin{scope}
   \clip (1.19,0) circle (1);
   \fill[marine!16] (.81,0) circle (1);
  \end{scope}
  \fill[slate!75] (0,0) circle (.19);
  \draw[slate,line width=.65pt] (0,0) circle (.19);
  \draw[marine,line width=.95pt] (.81,0) circle (1);
  \draw[oxide,line width=.95pt] (1.19,0) circle (1);
  \draw[slate!55,->] (0,-.01)--(2.58,-.01) node[right,slate] {$\omega_j$};
  \fill[white] (0,0) circle (.022);
  \fill[marine] (.81,0) circle (.021);
  \fill[oxide] (1.19,0) circle (.021);
  \node[slate] at (0,-.38) {$Q$};
  \node[marine] at (.19,.95) {$V_j$};
  \node[oxide] at (1.86,.95) {$W_j$};
  \node[slate] at (1,.38) {$V_j\cap W_j$};
  \node[oxide] at (1.97,-.19) {$L_j$};
 \end{scope}
 \begin{scope}[xshift=9.55cm,scale=1.04]
  \foreach \a in {0,45,...,315}{
   \begin{scope}[rotate=\a]
    \fill[oxide!24] (1,{sqrt(.99)}) arc[start angle=95.73917,end angle=-95.73917,radius=1]
     arc[start angle=-84.26083,end angle=84.26083,radius=1] -- cycle;
    \draw[oxide!75,line width=.44pt] (1,{sqrt(.99)}) arc[start angle=95.73917,end angle=-95.73917,radius=1];
    \draw[marine!65,line width=.44pt] (1,{sqrt(.99)}) arc[start angle=84.26083,end angle=-84.26083,radius=1];
   \end{scope}}
   \fill[slate] (0,0) circle (.1);
   \node[slate] at (0,.40) {$Q$};
 \end{scope}
\end{tikzpicture}
\caption{Moving balls in a coordinate plane, with the displacement enlarged. Left, the input on $Q$ lies inside $V_j$ and outside $W_j$. Right, eight positions of the crescents $L_j=W_j\setminus V_j$. Their bounded overlap is used to control the average loss.}
\label{fig:ball}
\end{figure}
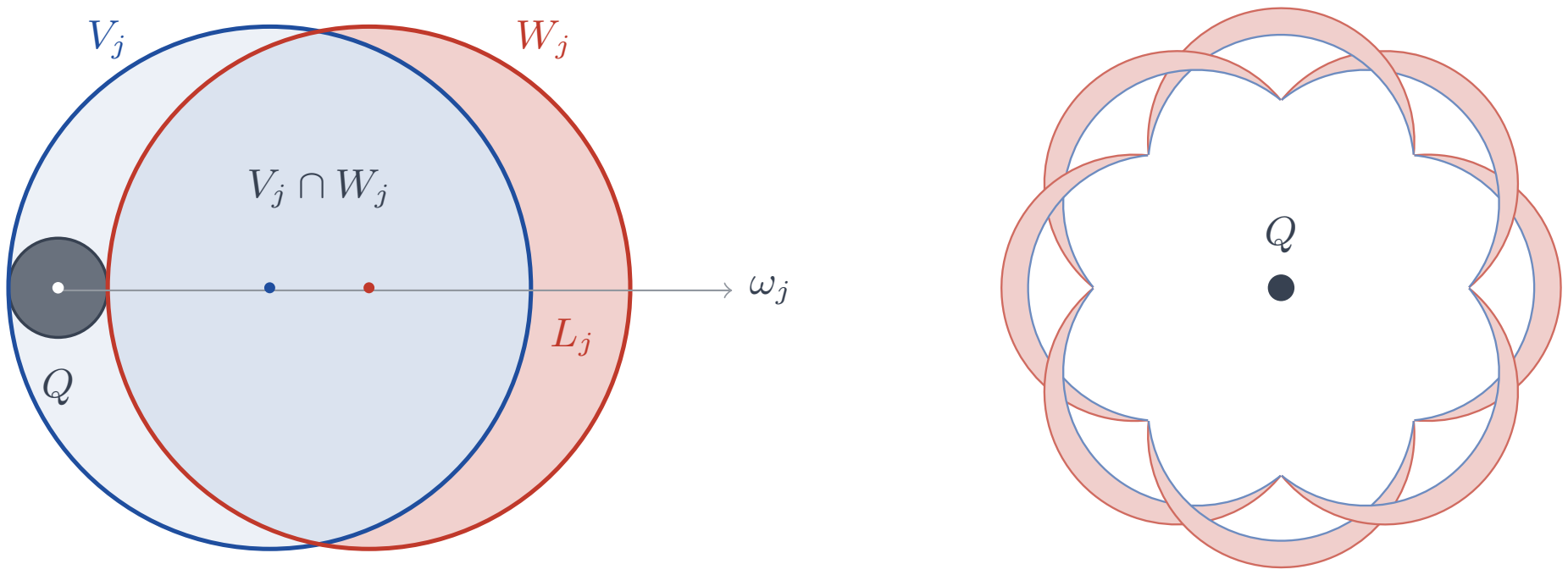

By Corollary~\ref{cor:continuity} it suffices to consider the unit ball $\mathbb B$
in $\R^d$, $d\ge2$. For an integer $N\ge2$ put $h=N^{-2}$,
$Q=\mathbb B(0,h)$ and $U=\mathbb B(0,3)$. For $0\le j<N$ define
\[
 \omega_j=(\cos(2\pi j/N),\sin(2\pi j/N),0,\ldots,0),\qquad
 V_j=\mathbb B((1-h)\omega_j,1),\quad W_j=\mathbb B((1+h)\omega_j,1).
\]
The small ball $Q$ lies in every $V_j$ and misses every $W_j$.
A coefficient vector that reconstructs an input supported in $Q$ on $V_j$
has little energy on $V_j\cap W_j$. Its synthesis on $W_j$ can therefore
be large only if energy accumulates on the crescent $L_j=W_j\setminus V_j$.
Figure~\ref{fig:ball} shows why averaging over directions helps.

\paragraph{Two geometric properties.}
For fixed $x$, the sequence $\one_{V_j}(x)$ changes at most twice in the linear
order $0,\ldots,N-1$, since membership is a single inequality in a cosine.
Also $\sum_j\one_{L_j}(x)\le4$. For $x\in L_j$ the squared distances give $x\cdot \omega_j>1$ and $|x|<2+h$. Write $x\cdot \omega_j=\rho\cos(2\pi j/N-\varphi)$, so $\rho>1$. With $H_\pm=(|x|^2+(1\pm h)^2-1)/(2(1\pm h))$,
\[
 H_+<x\cdot \omega_j\le H_-,\qquad
 H_--H_+=\frac{h(|x|^2-2+h^2)}{1-h^2}\le6h
 \quad (h\le1/2).
\]
The admissible cosine interval thus has length at most $6h$. On the circle the inverse image of an interval of length $l$ consists of at most two arcs of total length at most $4\sqrt{2l}$, by integrating $2(1-s^2)^{-1/2}$ on the interval in $[-1,1]$. Hence the count is at most $2+4\sqrt{12}/(2\pi)<5$.

\subsection{Reconstruction and weighted loss}\label{sec:loss}

We isolate the properties of these windows used in the argument.
Let $0<V=|S|<\infty$, and let $V_j,W_j$ be translates of $S$ contained in
a measurable set $U$ of finite measure, for $0\le j<N$. Assume that
\[
  Q\subset V_j\setminus W_j,\qquad |Q|>0,\qquad L_j=W_j\setminus V_j
\]
up to null sets, and that $\one_{V_j}(x)$ changes at most twice with $j$
for almost every $x$. For a discrete weighted exponential frame on $S$
with bounds $a=1/\kappa$ and $1$, write
$T_E c=\sum_\lambda c_\lambda\sqrt{w_\lambda}e_\lambda|_E$ for finite sums
and put $T=T_U$. Fix a common bound $\|T\|^2\le M$ for all such frames. On $U=\bigcup_j(V_j\cup W_j)$ one can
always take $M=2N$ by adding the upper bounds. For the balls above, integration
over the centers in $\mathbb B(0,4)$ gives the much smaller bound $M=4^d$, since
\[
 |\mathbb B|\|Tc\|_{L^2(U)}^2\le
 \int_{\mathbb B(0,4)}\|T_{\mathbb B(y,1)}c\|_2^2\,\dd y\le 4^d|\mathbb B|\|c\|^2
\]
for every finite sum, with the same exponentials used on each ball.
Denote the data --- the set $S$, the union $U$, the ball $Q$, the windows $V_j,W_j$, and the bound $M$ --- by $\mathcal G$.

\paragraph{Weighted overlap.}
Let $\Delta_{N-1}=\{\alpha\in[0,\infty)^N:\sum_j\alpha_j=1\}$. Put
\begin{equation}\label{eq:overlapLP}
 \mu(\alpha)=\left\|\sum_j\alpha_j\one_{L_j}\right\|_\infty,\qquad
 \mu_*=\min_{\alpha\in\Delta_{N-1}}\mu(\alpha).
\end{equation}
This is a finite LP. Minimize $t$ subject to $\alpha\in\Delta_{N-1}$ and
$\sum_{j\in J}\alpha_j\le t$ for each pattern $J=\{j:x\in L_j\}$ occurring
on a set of positive measure. Since $|L_j|=|V_j\setminus W_j|\ge|Q|$,
we have $\mu_*\ge1/N$. Rescaling the weights by $1/\mu_*$ shows that
$1/\mu_*$ is the maximum total weight of a fractional packing of the $L_j$.
For the balls, cyclic shifts of the weights preserve $\mu$. Averaging these
shifts gives the uniform weights, which minimize $\mu$ by convexity.
Thus $\mu_*\le4/N$ by Section~\ref{sec:moving}.

\paragraph{The reconstruction polynomial.}
For a real polynomial $p(x)=\sum_k p_k x^k$ write
\begin{equation}\label{eq:polyconst}
 \begin{aligned}
 \gamma_p&=\min_{a\le x\le1}
   \bigl(xp(x)^2-\kappa(1-xp(x))^2\bigr),\\
 \beta_p&=\max_{a\le x\le1} xp(x)^2,\qquad
 K_p=\sqrt M\sum_k |p_k|(4M)^k .
 \end{aligned}
\end{equation}
We use $p$ with $\gamma_p>0$, hence $\beta_p>0$.
For a unit vector $f\in L^2(Q)$, extended by zero, put
\[
 v=T^*f,\quad X_j=T_{V_j}^*T_{V_j},\quad H_j=T_{V_j}T_{V_j}^*,\qquad
 b_j=p(X_j)v=T_{V_j}^*p(H_j)f .
\]
The same vector $v$ works for all $j$, with $\|v\|\le1$.
The polynomial $p$ approximates the inverse of $H_j$ on its spectral interval
$[a,1]$. The constant $\gamma_p$ measures the gain on the common part of the
two windows, while $K_p$ controls the loss on their differences.

\begin{lemma}[Reconstruction and weighted loss]\label{lem:weightedloss}
For every such $f$ and every $\alpha\in\Delta_{N-1}$,
\begin{align}
 \|b_j\|^2&\le\beta_p,\qquad
 \|b_j\|^2-\kappa\|T_{V_j\cap W_j}b_j\|^2\ge\gamma_p,\label{gain}\\
 \sum_j\alpha_j\|T_{L_j}b_j\|^2&\le K_p^2\sqrt{\mu(\alpha)}.\label{eq:weightedloss}
\end{align}
Consequently
\begin{equation}\label{eq:obstruction}
 \sum_j\alpha_j\bigl(\|b_j\|^2-\kappa\|T_{W_j}b_j\|^2\bigr)
 \ge\gamma_p-\kappa K_p^2\sqrt{\mu(\alpha)} .
\end{equation}
\end{lemma}
\begin{proof}
Since $f$ vanishes on $W_j$, we have
\[
 \|T_{V_j\cap W_j}b_j\|\le\|T_{V_j}b_j-f\|
   =\|(H_jp(H_j)-I)f\|,\qquad
 \|b_j\|^2=\ip{H_jp(H_j)^2 f}f.
\]
Spectral calculus gives \eqref{gain}. It remains to control how the vectors
$b_j$ vary as the windows move.

\paragraph{A column estimate.}
For a finite-column operator $Z=(z_j)$ write
$\|Z\|_4=(\tr[(Z^*Z)^2])^{1/4}$. The map
$D:(z_j)\mapsto(\one_{V_j}z_j)$ has norm at most $4$ on this Schatten class.
Indeed, for nested increasing orthogonal projections $P_j$ and $Y=(P_jz_j)$,
we have $\ip{P_i z_i}{P_j z_j}=\ip{P_i z_i}{z_j}$ for $i\le j$. Thus
\[
 \|Y\|_4^4\le 2\|Y^* Z\|_{\rm HS}^2\le2\|Y\|_4^2\|Z\|_4^2
\]
by Cauchy--Schwarz for $YY^*$ and $ZZ^*$. Write $\one_{V_j}$ as its initial
value plus the two signed jumps. Each jump is a fixed function of $x$ of
modulus at most one times the increasing indicator that this jump has
occurred by index $j$. Hence $\|D\|_{4\to4}\le1+2\sqrt2<4$.
The column map $\X Z=(X_jz_j)=T^*D(TZ)$ therefore has norm at most $4M$.

\paragraph{The weighted loss.}
Normalize $y_j=\one_{L_j}Tb_j/\|T_{L_j}b_j\|$, taking $y_j=0$ if the
denominator vanishes. For $Y_\alpha=(\sqrt{\alpha_j}y_j)_j$ the support
condition and pointwise Cauchy--Schwarz give
\[
 \|Y_\alpha c\|^2\le
 \int_U\left(\sum_j\alpha_j\one_{L_j}\right)
             \left(\sum_j|c_j|^2|y_j|^2\right)\dd x
 \le\mu(\alpha)\|c\|^2.
\]
Also $\|Y_\alpha\|_{\rm HS}^2\le1$, so
$\|Y_\alpha\|_4^4\le\|Y_\alpha\|_{\rm op}^2\|Y_\alpha\|_{\rm HS}^2\le\mu(\alpha)$.
Set $Z_\alpha=p(\X)(T^*Y_\alpha)$. The column estimate gives
$\|Z_\alpha\|_4\le K_p\|Y_\alpha\|_4$.
Since $p(X_j)$ is self-adjoint, the $j$th coordinate of $Z_\alpha^*v$
is $\sqrt{\alpha_j}\ip{Tb_j}{y_j}=\sqrt{\alpha_j}\|T_{L_j}b_j\|$. Hence
\[
 \sum_j\alpha_j\|T_{L_j}b_j\|^2
 =\|Z_\alpha^*v\|^2\le\|Z_\alpha\|_4^2
 \le K_p^2\sqrt{\mu(\alpha)} .
\]
Subtracting $\kappa$ times this loss from the weighted gain proves
\eqref{eq:obstruction}.
\end{proof}

\subsection{The synthesis defect LP}\label{sec:deflp}

We now keep the count intensity $r$ and the expected losses $u_j$ on the
sets $L_j$. A small loss forces a large synthesis defect on $W_j$.
The trace-density identity converts this into a lower bound on $r$.

\begin{proposition}[The synthesis defect LP]\label{prop:defectLP}
For $\mathcal G$ and $p$ as in Section~\ref{sec:loss}, define
\begin{equation}\label{eq:defectLP}
 \begin{aligned}
 \DefLP(\mathcal G,p,\kappa)=\min_{r,u}\quad &r\\
 \text{subject to}\quad
 &r\ge V,\qquad u_j\ge0,\\
 &\frac{\beta_p}{|Q|}(r-V)+\kappa u_j\ge\gamma_p\quad(0\le j<N),\\
 &\sum_j\alpha_j u_j\le K_p^2\sqrt{\mu(\alpha)}
       \quad(\alpha\in\Delta_{N-1}).
 \end{aligned}
\end{equation}
Then, writing $s_+=\max\{s,0\}$,
\begin{equation}\label{eq:defvalue}
 \Full(S,\kappa)\ge\DefLP(\mathcal G,p,\kappa)
 =V+\frac{|Q|}{\beta_p}
    \bigl(\gamma_p-\kappa K_p^2\sqrt{\mu_*}\bigr)_+ .
\end{equation}
\end{proposition}

\begin{proof}
Take a feasible stationary law $\Pi$ of finite intensity, set $r=I(\Pi)$ and use
$f=\one_Q/\sqrt{|Q|}$. Put $u_j=\E_\Pi\|T_{L_j}b_j\|^2$. These quantities are
linear in $\Pi$. Lemma~\ref{lem:weightedloss} gives the last constraints
in \eqref{eq:defectLP} after taking expectations.

Let $P_j$ project onto $\ker T_{W_j}$ on the distinct positive sites.
Since $W_j$ is a translate of $S$, \eqref{eq:defect} and the spectral bounds give
\[
 \mathfrak t(P_j)=I_+-V\le r-V,\qquad
 I-\kappa T_{W_j}^*T_{W_j}\preceq P_j .
\]
Indeed the nonzero spectrum of $T_{W_j}^*T_{W_j}$ lies in $[1/\kappa,1]$.
Write $C_j:L^2(Q)\to\ell^2(\Lambda)$ for the map $f\mapsto b_j$.
By \eqref{gain}, $\|C_j\|^2\le\beta_p$. Translation of all sites modulates
synthesis on every window, so $P_jC_j$ satisfies the covariance in
Lemma~\ref{lem:transfer}. Consequently
\[
 |Q|\,\E_\Pi\|P_jb_j\|^2
 =\mathfrak t(P_jC_jC_j^*P_j)\le\beta_p(r-V).
\]
On the other hand, \eqref{gain} and the projection inequality give
$\gamma_p-\kappa u_j\le\E_\Pi\|P_j b_j\|^2$. This proves feasibility and hence
the first inequality of \eqref{eq:defvalue}.

Average the individual constraints with a minimizer of \eqref{eq:overlapLP}.
The last constraint for these weights gives the claimed lower bound on $r$.
Conversely, take every $u_j=K_p^2\sqrt{\mu_*}$ and $r$ equal to the right side
of \eqref{eq:defvalue}. All constraints hold, proving equality.
\end{proof}

For fixed $\alpha$ the right side of the last constraint in \eqref{eq:defectLP}
is a constant. In fact only finitely many $\alpha$ are needed. The incidence
patterns in \eqref{eq:overlapLP} divide the simplex into finitely many polytopes
on each of which $\mu$ is linear. Since $\sqrt{\mu}$ is concave there, the
constraints at the vertices suffice. To compute the value, \eqref{eq:defvalue}
requires only the smaller overlap LP. The equality in \eqref{eq:defvalue}
computes the relaxed minimum without assuming that a stationary law realizes
the minimizing losses.

\subsection{The density bound on balls}\label{sec:ballproof}

\begin{proof}[Proof of Theorem~\ref{thm:ball}]
Use the unit ball and the windows in Section~\ref{sec:moving}, with $M=4^d$.
Cyclic symmetry and \eqref{eq:weightedloss} give
\[
 \frac1N\sum_{j=0}^{N-1}\|T_{L_j}b_j\|^2\le\frac{2K_p^2}{\sqrt N}.
\]
We choose $p$ to make $\gamma_p\ge1/2$ and then $N$ to make the last bound
at most $1/(4\kappa)$.

\paragraph{Polynomial choice.}
Put $m=\lceil2\sqrt\kappa\rceil$. For the Chebyshev polynomial
$\TT_n(\cos t)=\cos(nt)$ set
\begin{equation}\label{poly}
 R_m(x)=\frac{(-1)^m\TT_{2m+1}(\sqrt x)}{(2m+1)\sqrt x},
 \qquad p(x)=\frac{1-R_m(x)}{x}.
\end{equation}
Oddness and $\TT'_{2m+1}(0)=(-1)^m(2m+1)$ show that $R_m(0)=1$ by continuity
and that $p$ is a polynomial of degree $m-1$. For $a\le x\le1$ we have
\begin{equation}\label{res}
 \sqrt{x}|R_m(x)|\le(2m+1)^{-1}\le\sqrt a/4,\qquad |R_m(x)|\le1/4.
\end{equation}
It follows that
\[
 xp(x)^2-\kappa R_m(x)^2
 =\frac{(1-R_m(x))^2-\kappa xR_m(x)^2}{x}
 \ge\frac{9/16-1/16}{x}\ge\frac12,\qquad
 \sqrt x\,|p(x)|\le2\sqrt\kappa.
\]
Thus $\gamma_p\ge1/2$ and $\beta_p\le4\kappa$.
The Chebyshev recurrence bounds the sum of absolute coefficients of
$\TT_n$ by $3^n$, so $\sum_k|p_k|\le 3^{2m+1}/(2m+1)\le9^m$.
Consequently
\begin{equation}\label{eq:ballparams}
 K_p\le K_0:=\sqrt M\,9^m(4M)^{m-1}
   =\frac{(36M)^m}{4\sqrt M},\qquad
 N=\left\lceil64\kappa^2 K_0^4\right\rceil .
\end{equation}

\paragraph{Excess density.}
Now $\kappa K_p^2\sqrt{\mu_*}\le2\kappa K_0^2/\sqrt N\le1/4$.
Since $|Q|=VN^{-2d}$, Proposition~\ref{prop:defectLP} gives
\begin{equation}\label{eq:ballexplicit}
 \frac{\DD_{\mathbb B}(\kappa)}{V}-1
 \ge\frac{\DefLP(\mathcal G,p,\kappa)}{V}-1
 \ge\frac{1}{16\kappa N^{2d}} .
\end{equation}
To simplify the bound, use $N\le128\kappa^2 K_0^4$ and $m\le2\sqrt\kappa+1$.
Since $\log\kappa\le(2/e)\sqrt\kappa$,
\[
 \begin{aligned}
 \log N
 &\le -\log2+2\log\kappa+4m\log36+(4m-2)d\log4\\
 &\le(4/e+12\log36+10d\log4)\sqrt\kappa
 \le(45+14d)\sqrt\kappa.
 \end{aligned}
\]
Hence $\log(16\kappa N^{2d})\le(4+90d+28d^2)\sqrt\kappa
\le75d^2\sqrt\kappa$ for $d\ge2$. Scaling gives \eqref{eq:ballgap} on every ball.
For $\kappa>1$, Proposition~\ref{prop:bss} gives
\begin{equation}\label{eq:ballupper}
 0<\frac{\DD_{\mathbb B}(\kappa)}{|\mathbb B|}-1
 \le\frac{4\sqrt\kappa}{(\sqrt\kappa-1)^2}
 \longrightarrow0\qquad(\kappa\to\infty).
\end{equation}
This proves the limiting assertion.
\end{proof}

In particular a frame on a ball with relative excess $0<\rho=D^-(\Lambda)/|\mathbb B|-1<1$
satisfies $\kappa\ge(75d^2)^{-2}\log^2(1/\rho)$. The same estimate holds on
every ellipsoid by affine invariance. The deterministic inequality
\eqref{eq:obstruction} also excludes a Riesz basis directly. Its right side is
at least $1/4$ for the uniform weights above, whereas a basis would give
$T_{W_j}^*T_{W_j}\succeq\kappa^{-1}I$ for every $j$.

\subsection{The disk near isometry}\label{sec:disk}
Let $D$ be the disk of area one in $\R^2$. The defect LP applies at all finite
ratios. Near isometry an explicit Fourier test gives a larger lower bound.

\begin{proposition}\label{prop:disk}
Every positive sampling measure for $D$ with bound ratio at most $\kappa$ satisfies
\begin{equation}\label{eq:disk}
 D^-(\supp\sigma)\ge\max\left\{1,\frac{906}{840+1000q(\kappa)}\right\}.
\end{equation}
\end{proposition}
\begin{proof}
Write $u=\pi|z|^2$ and let $L_j$ be the ordinary Laguerre polynomials with $L_j(0)=1$. Use the test
\begin{equation}\label{eq:diskcoeff}
 P(z)=\frac{e^{-u}}{1000}\sum_{j=0}^7 c_j L_j(2u),\qquad
 (c_j)_{j=0}^7=(924,-77,-53,49,2,-6,0,1).
\end{equation}
The Fourier transform multiplies the $j$th term by $(-1)^j$. Appendix~\ref{app:disk} verifies both sign conditions by rational arithmetic. Thus $P(0)=840/1000$ and $\dP(0)=906/1000$. Apply Theorem~\ref{thm:main}.
\end{proof}

\begin{remark}[Three density bounds on two intervals and the disk]
Take $\kappa=3/2$, so $q(\kappa)=1/24$. For the two intervals $S_*$ in
\eqref{eq:first}, transfer gives the exact density $5/4$, whereas
\eqref{eq:hierarchy} and \eqref{eq:intervalcomparison} give
\[
 \Fou(S_*,3/2)\le\Win(S_*,3/2)
 \le\frac{120}{101}<\frac54=\Full(S_*,3/2).
\]
For the disk $D$, Section~\ref{sec:transferlimit} gives $|T|\le1$ for every
admissible transfer. The Fourier test \eqref{eq:diskcoeff} gives
\[
 1<\frac{2718}{2645}\le\Fou(D,3/2)\le\Win(D,3/2)\le\Full(D,3/2).
\]
For $\kappa\ge3+2\sqrt2$ one has $q(\kappa)\ge1$. Then even the window LP
gives at most one by Theorem~\ref{thm:window}, and transfer still gives
$|T|\le1$. For the windows and polynomial in Section~\ref{sec:ballproof},
rescaled to $D$, the defect LP gives
\[
 \max\{1,\Win(D,\kappa)\}=1
 <\DefLP(\mathcal G,p,\kappa)\le\Full(D,\kappa).
\]
\end{remark}

On the disk, density one requires $q(\kappa)\ge 33/500$ by \eqref{eq:disk}, hence
$\kappa\ge(\sqrt{533/500}+\sqrt{33/500})^2>1.6624$.

For the unweighted Riesz basis problem on the disk, the convention of \cite[Theorem~3]{KNO} gives $\kappa\le K^2$. Hence \eqref{eq:disk} would imply $K\ge\sqrt{533/500}+\sqrt{33/500}>1.289$, improving the conditional estimate $K\ge\sqrt{(1+\sqrt5)/2}$. While \cite{OC,Wan} settle nonexistence, \eqref{eq:disk} applies to redundant frames with arbitrary positive weights.

\section{Near-isometry at fixed dimension}\label{sec:worst}

The elementary upper bound $\Fou(S,\kappa)\le 1/q(\kappa)$ suggests two requirements for a nearly optimal test. Its integral should be close to one and its height at the origin should be small. A long, low triangle has both properties. We construct a spectrum whose covariogram dominates such a triangle by distributing many short intervals through a much longer interval.

\subsection{A supply of nearly uniform differences}
\begin{lemma}\label{lem:grid}
Fix $0<p<1$. For all sufficiently large integers $M$ there are sets $J\subset\{0,\ldots,M-1\}$ with
\begin{align}
 n:=\#J &=pM+O(M^{7/8}),\notag\\
 r_k:=\#\{j:j,j+k\in J\}
 &=p^2(M-k)+O(M^{7/8}),\qquad 1\le k<M,\label{eq:diff}
\end{align}
where the error is uniform in $k$.
\end{lemma}

\begin{proof}
Select each index independently with probability $p$. For a fixed $k>0$, the pairs $(j,j+k)$ form a path in each residue class modulo $k$. Color the edges of each path alternately with two colors. Within each color the edges have disjoint endpoints, so the indicators that both endpoints are selected are independent Bernoulli variables with mean $p^2$.

For a sum of at most $M$ independent, centered random variables bounded by one, the fourth moment is $O(M^2)$. In the expansion only terms with no singleton index survive. Apply this estimate to each color and use $(a+b)^4\le8(a^4+b^4)$. It follows that $\mathbb E|r_k-p^2(M-k)|^4=O(M^2)$, uniformly in $k$. The same estimate holds for $n-pM$. Markov's inequality and a union bound show that the probability of any deviation exceeding $M^{7/8}$ is $O(M^{-1/2})$.
\end{proof}

\subsection{Saturation of the Fourier bound}
For the sets in Lemma~\ref{lem:grid}, put
\[
 S=\frac{J+[0,1)}{n},\qquad L=\frac{(1-\delta)M}{n},\qquad 0<\delta<1.
\]
Then $|S|=1$. Its covariogram is even, is affine between successive points of $n^{-1}\Z$, and takes the values
\[
 g_S(k/n)=r_k/n\quad(k\ge0),\qquad r_0=n,\qquad r_k=0\quad(k\ge M).
\]
In fact, each pair of cells contributes a translate of $T_{1/n}$. For fixed $p,\delta$ and large $M$, we have
\[
 g_S(k/n)\ge p^2(L-k/n)_+\qquad(k\ge0).
\]
For $1\le k<nL$, the margin $p^2\delta M$ in the difference count absorbs the error in \eqref{eq:diff}. At zero, $p^2L\to p(1-\delta)<1$. The right side is convex as a function of $k/n$ on the positive half-line, so linear interpolation gives $g_S\ge p^2 T_L$ everywhere.

By Lemma~\ref{lem:triangle},
\begin{equation}\label{eq:limit}
 \Fou(S,\kappa)\ge\frac{p^2L^2}{p^2L+q(\kappa)}
 \ \longrightarrow\ \frac{(1-\delta)^2}{p(1-\delta)+q(\kappa)}
 \qquad(M\to\infty).
\end{equation}
Let $\delta\downarrow0$ and then $p\downarrow0$. This proves \eqref{eq:sharpLP} for $d=1$, including divergence at the isometric endpoint. The spike of $g_S$ at zero is harmless here. Its height remains one, but the minorant only needs the much smaller height $p^2L$.

For $d>1$ replace $S$ by $S\times[0,1]^{d-1}$. The covariogram factors. Multiply each one-dimensional test by smooth autocorrelations minorizing $T_1$ in each extra coordinate, as in Lemma~\ref{lem:triangle}. Their values at zero and their integrals tend to one. Hence the limiting quotient in \eqref{eq:limit} is unchanged.

Each spectrum constructed above has an explicit exponential Riesz basis. In one dimension use
\[
 \Lambda=n\Z+\frac{n}{M}\{0,\ldots,n-1\}.
\]
Writing $y=x+j/n$ with $0\le x<1/n$, $j\in J$, gives the $n$-component version of the factorization in Section~\ref{sec:cosets}. The matrix on the $n$ cells is $(e^{2\pi i jk/M})_{j\in J,\,0\le k<n}$, a Vandermonde matrix on distinct nodes. It is invertible. Tensoring with the ordinary Fourier basis gives the higher-dimensional claim. The condition numbers of these matrices need not be uniform.

\subsection{The worst-case order}

\begin{proof}[Completion of the proof of Theorem~\ref{thm:worst}]
The upper bound is Proposition~\ref{prop:bss}. Equation~\eqref{eq:gridupper} shows that unit-volume grid unions suffice for the density supremum. For the Fourier LP, the examples in \eqref{eq:limit} and their products attain the universal upper bound $1/q(\kappa)$ in the limit. Theorem~\ref{thm:main} now gives the lower bound in \eqref{eq:worst}, including divergence at isometry. Substituting $\kappa=(1+\epsilon)/(1-\epsilon)$ gives \eqref{eq:eps}.
\end{proof}

\paragraph{A converse for Fourier frames on the circle.}
Let $m_J(\epsilon)$ be the minimum number of positively weighted samples on $\R/\Z$ giving squared-norm bounds $1\pm\epsilon$ on the span of $\{e_j:j\in J\}$, where $J\subset\Z$ and $\#J=n$. Set $0\le\epsilon<1$ and $\kappa=(1+\epsilon)/(1-\epsilon)$. For $S=(J+[0,1))/n$, lifting nodes $t_i$ of weights $w_i$ to $n(\Z+t_i)$ with weights $nw_i$ gives the same bounds on $S$ by Parseval on $[0,1/n)$, as in Section~\ref{sec:bss}. Thus $m_J(\epsilon)\ge n\DD_S(\kappa)$, and \eqref{eq:limit} gives $\limsup_{n\to\infty}\sup_{\#J=n}m_J(\epsilon)/n\ge\epsilon^{-2}-1$ for fixed $\epsilon>0$. The nodes are unrestricted. Compare Bartel's finite cyclic examples \cite[Corollary~3.5]{Bartel}.

For a single example at all tolerances let $a=\lfloor n/2\rfloor$, $b=n-a$, $N=ab+1$ and $J=\{0,\ldots,a-1\}\cup\{a,2a,\ldots,ba\}$, $n\ge2$. Its differences contain $1,\ldots,N-1$ as in the exact discretization argument of \cite[Theorem~3.4]{DPTT}. Interpolation on $n^{-1}\Z$ gives $g_S\ge N^{-1}T_{N/n}$. By rank and Lemma~\ref{lem:triangle},
\[
 m_J(\epsilon)\ge\max\{n,N/(1+nq(\kappa))\},
 \qquad m_J(\epsilon)\asymp\sup_{\#J'=n}m_{J'}(\epsilon)
 \asymp\min\{n^2,n/\epsilon^2\}.
\]
Indeed $q=\epsilon^2/(1-\epsilon^2)$, so rank suffices when $\epsilon^2>1/2$. For the upper bounds apply \eqref{eq:BSS} to a fine Fourier grid, or use Carath\'eodory on the outer products with common diagonal to retain at most $n^2-n+1$ nodes exactly \cite{BKPSU}. At $\epsilon=0$ take $n/0=\infty$ and use the $N$-point grid for equality $m_J(0)=N$. This realizes the general order in \cite[Theorem~1.1]{Bartel} on the full circle.

\section{Near-isometry in high dimension}\label{sec:highdim}

In Theorem~\ref{thm:highdim} the ball has volume one in every dimension. The distance between two independent uniform points concentrates near $r_d=\sqrt2 R_d$. We place the first zero of a classical packing test at this distance. Its height at the origin determines where our lower bound meets the BSS upper bound. Dilation then gives the lower bound at higher accuracies.

\subsection{The two density bounds}

Proposition~\ref{prop:bss} gives $\DD_{\mathbb B_d}(\kappa_d)\le(\sqrt{\kappa_d}+1)^4/a_d^2=2^{2\theta d+o(d)}$. For the other upper bound take a lattice packing of $\mathbb B_d$ of density at least $c d^2 2^{-d}$, available by Klartag \cite[Theorem~1.1]{Klartag}. The ball embeds up to null sets in the quotient by the packing lattice $\Gamma$. Fourier series there give tight sampling on $\Gamma^*$ with weight $1/\operatorname{covol}(\Gamma)$ per site. Thus
\begin{equation}\label{eq:kl}
 \DD_{\mathbb B_d}(\kappa_d)\le\DD_{\mathbb B_d}(1)\le\operatorname{covol}(\Gamma)\le C2^d/d^2 .
\end{equation}
Together these give $U(\theta)=\min\{2\theta,1\}$.

The lower bound $L_{\rm B}$ in \eqref{eq:explicitrate} agrees with $U$ up to $\theta_*$. For a comparison beyond this range, take $\theta_0=\alpha/2$. Then $2^{2b-4\theta_0}=1/2$, so
\begin{equation}\label{eq:gapbench}
 L_{\rm B}(\theta_0)=\alpha-\tfrac12\log_2(4/3)=0.34978620\ldots,
 \qquad U(\theta_0)=\alpha .
\end{equation}
The two density estimates at this accuracy differ by a factor $(4/3)^{d/2+o(d)}$.

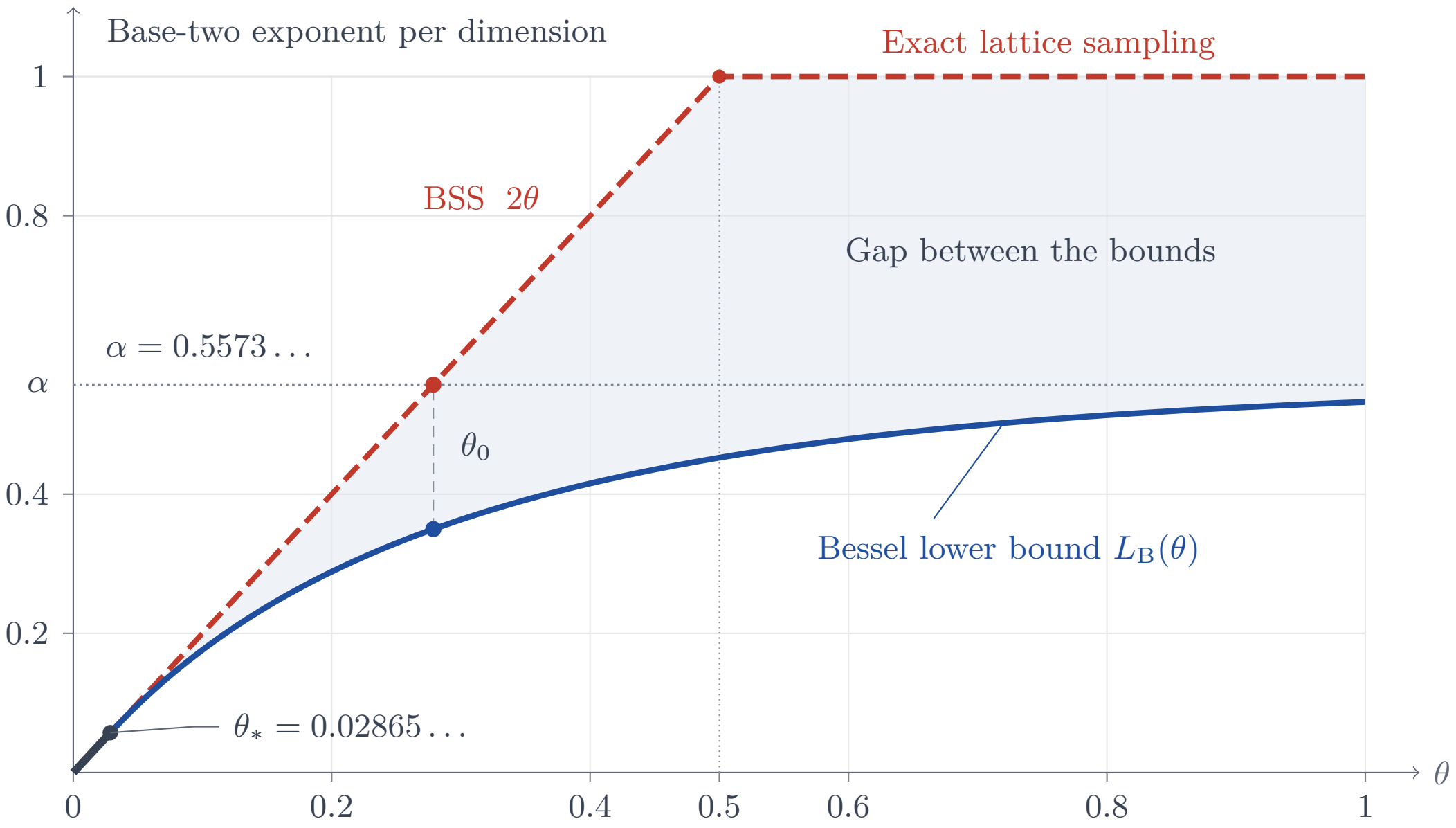
\begin{figure}[!htb]
\centering
\begin{tikzpicture}[x=12.35cm,y=6.65cm,font=\footnotesize]
 \def\Bconst{0.0573049591}
 \def\Xstar{0.02865247955}
 \def\AlphaRate{0.5573049591}
 \def\Xtest{0.27865247955}
 \def\Ytest{0.34978620947}
 \def\LPbranch{plot[domain=\Xstar:1,samples=165,variable=\u]
       (\u,{\Bconst+.5*ln(2-pow(2,2*\Bconst-4*\u))/ln(2)})}
 \path[fill=marine!7] \LPbranch
       -- (1,1) -- (.5,1) -- cycle;
 \foreach \v in {.2,.4,.6,.8,1}{
     \draw[slate!11] (\v,0)--(\v,1);}
 \foreach \v/\lab in {0.2/0.2,0.4/0.4,0.8/0.8,1/1}{
     \draw[slate!14] (0,\v)--(1,\v);
     \draw[slate!65] (0,\v)--(-.008,\v) node[left,slate] {$\lab$};}
 \draw[slate!80,->] (0,0)--(1.042,0) node[right] {$\theta$};
 \draw[slate!80,->] (0,0)--(0,1.10);
 \node[slate,anchor=west] at (.015,1.062) {Base-two exponent per dimension};
 \foreach \v/\lab in {0/0,0.2/0.2,0.4/0.4,0.5/0.5,0.6/0.6,0.8/0.8,1/1}{
     \draw[slate!65] (\v,0)--(\v,-.013) node[below,slate] {$\lab$};}
 \draw[slate!65,densely dotted,line width=.7pt] (0,\AlphaRate)--(1,\AlphaRate);
 \node[left,slate] at (-.008,\AlphaRate) {$\alpha$};
 \node[slate,anchor=west] at (.014,.613) {$\alpha=0.5573\ldots$};
 \draw[slate!55,densely dotted] (.5,0)--(.5,1);
 \draw[oxide,line width=1.45pt,dash pattern=on 5.5pt off 2.3pt]
        (\Xstar,\Bconst)--(.5,1)--(1,1);
 \fill[oxide] (.5,1) circle (1.9pt);
 \node[oxide,anchor=south] at (.755,1.005) {Exact lattice sampling};
 \node[oxide,anchor=east] at (.372,.826) {BSS $\;2\theta$};
 \node[slate] at (.741,.747) {Gap between the bounds};
 \draw[marine,line width=1.6pt] \LPbranch;
 \draw[slate,line width=2.15pt] (0,0)--(\Xstar,\Bconst);
 \fill[slate] (\Xstar,\Bconst) circle (2.1pt);
 \draw[slate!80] (\Xstar,\Bconst)--(.093,.066)--(.113,.066);
 \node[slate,anchor=west] at (.113,.066) {$\theta_* = 0.02865\ldots$};
 \draw[slate!60,densely dashed] (\Xtest,\Ytest)--(\Xtest,\AlphaRate);
 \fill[marine] (\Xtest,\Ytest) circle (2.2pt);
 \fill[oxide] (\Xtest,\AlphaRate) circle (2.2pt);
 \node[slate,anchor=west] at (.289,.469) {$\theta_0$};
 \node[marine,anchor=west] at (.565,.319) {Bessel lower bound $L_{\rm B}(\theta)$};
 \draw[marine] (.666,.365)--(.72,.5022);
\end{tikzpicture}
\caption{Sampling on a ball of volume one when $\kappa_d-1=2^{-\theta d}$. The Bessel lower bound and the upper bound $U(\theta)=\min\{2\theta,1\}$ agree on the dark initial segment. The vertical segment at $\theta_0=\alpha/2$ illustrates \eqref{eq:gapbench}.}
\label{fig:rates}
\end{figure}

\subsection{The Bessel test at the typical separation}

Write $g_d(r)=|B_d\cap(B_d+z)|$ for $|z|=r$. Slicing the two caps gives
\begin{equation}\label{eq:capvol}
 g_d(xr_d)=
 \frac{\int_{x/\sqrt2}^1(1-t^2)^{(d-1)/2}\dd t}
 {\int_0^1(1-t^2)^{(d-1)/2}\dd t}
 =(1-x^2/2)^{d/2+o(d)}
\end{equation}
for fixed $0\le x<\sqrt2$, with equality to one at zero. Indeed, restricting the numerator to an interval of length $1/d$ at its left endpoint suffices for the lower estimate. The density of the distance divided by $r_d$ is proportional to $x^{d-1}g_d(xr_d)$, and $x\sqrt{1-x^2/2}$ is largest at $x=1$.

\begin{lemma}\label{lem:radialminor}
There are radial $P_d\in\PP_{B_d}$ such that
\begin{equation}\label{eq:besstest}
 \widehat P_d(0)=2^{o(d)},\qquad
 P_d(0)/\widehat P_d(0)=2^{-bd+o(d)},\qquad
 P_d(r)\le0\quad(r\ge r_d).
\end{equation}
\end{lemma}
\begin{proof}
Take $\nu=d/2$, let $j=j_{\nu,1}$ be the first positive zero of $J_\nu$, and put
\[
 \Phi_\nu(t)=\Gamma(\nu+1)(2/t)^\nu J_\nu(t),\qquad
 A_d(xr_d)=c_d\,\frac{\Phi_\nu(jx)^2}{1-x^2},
\]
using continuous values at $x=0,1$. Normalize $A_d$ to have integral one. By the Levenshtein construction \cite[Proposition~6.1]{CE}, applied to the profile $x\mapsto\Phi_\nu(jx)^2/(1-x^2)$, one has $\widehat A_d\ge0$ and
\begin{equation}\label{eq:besselheight}
 A_d(0)=c_d=2^{d/2}\frac{j^d}{4^d\Gamma(\nu+1)^2}=2^{-bd+o(d)} .
\end{equation}
The factor $2^{d/2}$ comes from $|\mathbb B(0,r_d/2)|=2^{-d/2}$. The last equality uses Stirling's formula and $j/\nu\to1$.

Outside $r_d$ the sign is immediate. Inside the ball we must compare $A_d$ with $g_d$. The Bessel product shows that
\[
 A_d(xr_d)/c_d=(1-x^2)\prod_{m\ge2}(1-j^2x^2/j_{\nu,m}^2)^2
\]
decreases on $[0,1]$. For fixed $0<x<1$ put $v=\sqrt{1-x^2}$. Debye's formula gives
$\nu^{-1}\log J_\nu(\nu x)\to v+\log(x/(1+v))$.
Since $\Phi_\nu$ decreases up to its first zero, we can bound $\Phi_\nu(jx)$ between $\Phi_\nu(\nu(x+\delta))$ and $\Phi_\nu(\nu(x-\delta))$ for any sufficiently small fixed $\delta>0$ and all large $d$. Letting $\delta\downarrow0$ and using Stirling's formula gives
\[
 \lim_d \nu^{-1}\log\Phi_\nu(jx)=\log(2/e)+v-\log(1+v).
\]
See \cite[10.19.3, 10.21.15 and 10.21.32]{DLMF} for the Bessel formulas. Combining with \eqref{eq:capvol} and \eqref{eq:besselheight}, we obtain
\[
 \lim_d\frac1d\log\frac{A_d(xr_d)}{g_d(xr_d)}
 =v-\log(1+v)-\tfrac12\log(1+v^2)\le0 .
\]
Indeed the right side vanishes at $v=0$ and has derivative $v/(1+v)-v/(1+v^2)\le0$ on $[0,1]$.

The upper estimate holds uniformly. If $x_d\to x\in(0,1)$, bound the numerator at $x_d$ by its value at $x-\delta$, use \eqref{eq:capvol} for the denominator by monotonicity, and let $\delta\downarrow0$. If $x_d\to1$, expand $\Phi_\nu$ at its first zero: the double zero cancels the factor $1-x^2$ and the quotient has a finite limit. If $x_d\to0$, use $A_d(0)$ and $g_d(0)=1$. Compactness gives
\[
 C_d=\max\left\{1,\sup_{0\le r\le r_d}A_d(r)/g_d(r)\right\}=2^{o(d)}.
\]
Finally put $P_d(z)=C_d^{-1}A_d(z)e^{-\varepsilon_d|z|^2}$. The Gaussian gives a Schwartz function, preserves $P_d\le g_d$ and preserves Fourier positivity by convolution. By dominated convergence choose $\varepsilon_d>0$ small enough that $\int P_d\ge1/(2C_d)$. Since $\int P_d\le\int g_d=1$, this proves \eqref{eq:besstest}.
\end{proof}

\subsection{Optimizing the dilation}

\begin{proof}[Completion of the proof of Theorem~\ref{thm:highdim}]
For fixed $1\le u<\sqrt2$ set
\[
 h(u)=-\tfrac12\log_2(2-u^2),\qquad
 \lambda_d(u)=\frac{g_d(ur_d)}{g_d(r_d)}=2^{-dh(u)+o(d)},\qquad
 Q_d(z)=\lambda_d(u)P_d(z/u).
\]
The ratio $g_d(ur)/g_d(r)$ is nonincreasing where positive, since $g_d$ is nonincreasing and log-concave by Brunn--Minkowski. Thus $\lambda_d(u)g_d(r)\le g_d(ur)$ for $0\le r\le r_d$. Beyond $ur_d$ we have $Q_d\le0$. This proves $Q_d\in\PP_{B_d}$.

Dilation multiplies the integral relative to the height by $u^d$ but reduces the height by the factor $\lambda_d(u)$. Since $q(\kappa_d)=2^{-2\theta d+o(d)}$, Theorem~\ref{thm:main} and \eqref{eq:besstest} give
\begin{equation}\label{eq:optimrate}
 \liminf_d F_d(\theta)\ge
 \liminf_d\frac1d\log_2\frac{\widehat Q_d(0)}{Q_d(0)+q(\kappa_d)}
 =\log_2 u+\min\{b,2\theta-h(u)\}.
\end{equation}
Here $\log_2 u+b$ increases with $u$, while $\log_2 u+2\theta-h(u)$ decreases. For $2\theta\le b$ take $u=1$. Otherwise the two terms agree at $u^2=2-2^{2b-4\theta}$. This proves \eqref{eq:explicitrate} and hence \eqref{eq:ratesandwich}. On $[0,\theta_*]$ the bounds coincide, giving \eqref{eq:rates}.
\end{proof}

\begin{remark}[Stronger packing tests]
Theorem~\ref{thm:highdim} uses only the classical test; the following improve the constant and are not needed for it. At isometry $q=0$, so letting $u\uparrow\sqrt2$ gives the lower exponent $\alpha=b+1/2$. By Proposition~\ref{prop:sign}, any improvement in the sphere packing LP transfers directly to this endpoint. The Kabatiansky--Levenshtein bound via Cohn and Zhao \cite[Theorem~3.4]{CZ} gives $0.59905\ldots$, and the Mellin construction in \cite[Chapter~1, Theorem~1.1]{OAI} gives the optimal packing LP exponent $\tfrac12\log_2(2\pi/e)=0.60440\ldots$.

For $\kappa_d>1$ we also need an interior estimate. If a Schwartz packing test with exponent $\alpha'$ lies below $2^{o(d)}g_d$ after scaling to sign radius $r_d$ and integral one, the same dilation argument gives \eqref{eq:explicitrate} with $b'=\alpha'-1/2$. The corresponding endpoints $b'/2$ would then be $0.04952788\ldots$ and $\tfrac14\log_2(\pi/e)=0.05220027\ldots$, respectively.
\end{remark}

\appendix
\section{Finite certificates for the interval case}\label{app:cert}

We prove \eqref{eq:dualrate} for $S=S_{a,h}$ with $0<h<\ell$. Let $T$ be the enlarged set in Theorem~\ref{thm:unequal}, with $|T|=1+\min(h,\ell-h)$, and let $\alpha=(3/\kappa-1)/2$, $\beta=(3-1/\kappa)/2$. Fix an integer $R\ge2$.

\paragraph{Testing the local count.}
Write $T$ as a finite union of disjoint intervals $I_r$ of lengths $b_r>0$. In $L^2(T)$ take the orthonormal family
\[
 e_{r,k}(x)=b_r^{-1/2}\one_{I_r}(x)e^{2\pi i kx/b_r},\qquad |k|\le\lfloor Rb_r\rfloor .
\]
Its span $E_R$ has dimension $N=2R|T|+O_T(1)$. Take a $\rho$-net $\mathcal N_R$ of its unit sphere with $\rho=\alpha/32$. For example, with $m=\lceil\sqrt{2N}/\rho\rceil$, normalize all nonzero coefficient vectors of norm at most two in $m^{-1}\Z[i]^N$. Rounding and normalizing moves each unit vector by at most $\rho$. Use \eqref{eq:pull} to form
\[
 A_R(Z)=\frac{16|T|}{\alpha^2}\sum_{u\in\mathcal N_R}P_u(Z).
\]
If $A_R(Z)<|T|$, then $3\alpha/4\le Q_\sigma(u)\le\beta+\alpha/4<2$ on the net. Let $M$ be the norm of this positive form on $E_R$. Its values on two unit vectors within $\rho$ differ by at most $2M\rho$. Thus $M\le2/(1-2\rho)<3$ and $Q_\sigma(u)\ge\alpha/2$ on the entire unit sphere.

All pulled-back tests are bounded and their union over integer $R,m$ is countable, so we may include them in $\mathcal U$. For a prescribed dense family approximate the finite list with total uniform error $1/R$ in $A_R$. Indeed the unit-interval Sobolev estimate of Lemma~\ref{lem:continuous} gives $Q_\sigma(f)\le C'_S\|f\|_2^2$ uniformly on $\mathcal X_S$ since $S$ is bounded. Hence the penalties are uniformly Lipschitz on the unit sphere.

Let $n_R=\eta([-R,R])$. The subspace of $E_R$ whose Fourier transforms vanish at all sites in $[-R,R]$ has dimension at least $(N-n_R)_+$. If $A_R<|T|$, the exterior energy of each unit vector in it is at least $\alpha/2$. Taking the trace gives
\[
 \tfrac\alpha2(N-n_R)_+\le\sum_{r,k}\int_{|\xi|>R}|\widehat e_{r,k}(\xi)|^2\dd\sigma(\xi)
 \le\Theta_R=O_{S,T}(\log(2+R)).
\]
Indeed $|\widehat e_{r,k}(\xi)|^2\le(b_r+1/(\pi^2 b_r))/(1+|\xi-k/b_r|^2)$ by direct integration. The unit-interval mass bound gives an exterior integral $O_{S,T}((1+R-|k|/b_r)^{-1})$ per mode. Summing yields the harmonic bound.

\paragraph{Averaging the Gaussian cost.}
Use $\psi$ and $F$ from Section~\ref{sec:dual}. Put $b=\sqrt{\log R}$, $\phi_b=(\psi-\psi(b))_+$, $J=\lceil R(R+b)\rceil$ and $M_R=2J+1$. Define
\[
 G_R(Z)=\min\{N,\eta(\phi_b)\},\qquad
 D_R(Z)=F(Z)+A_R(Z)+\frac1{M_R}\sum_{j=-J}^J
 [G_R(\tau_{-j/R}Z)-G_R(Z)] .
\]
This has the form \eqref{eq:pointdual} since $G_R$ is bounded continuous. Also $F\ge G_R$. Select $\min(n_R,N)$ sites in $[-R,R]$, including multiplicities. Their contribution to any translate of $\eta(\phi_b)$ is at most $N$, so the truncation preserves their lower bound. For each selected $x$,
\[
 R^{-1}\sum_{j=-J}^J\phi_b(x-j/R)\ge c_R:=
 \left(\int_{\R}\phi_b-2/R\right)_+=1-O(R^{-1}).
\]
The mesh covers the support. Its error is at most $\operatorname{Var}(\phi_b)/R\le2/R$ and the integral loss is $O((1+b)e^{-\pi b^2})$. Hence
\[
 D_R\ge A_R+\frac{Rc_R}{M_R}\min\{n_R,N\}
 \ge\min\left\{|T|,\frac{Rc_R}{M_R}
               (N-2\Theta_R/\alpha)_+\right\}.
\]
Since $M_R/R=2R+2\sqrt{\log R}+O(R^{-1})$, this proves \eqref{eq:dualrate}.\hfill$\square$

\section{Verification of the Fourier test for the disk}\label{app:disk}

This appendix gives a finite verification of \eqref{eq:diskcoeff}. All numerical comparisons below are rational. For $u=\pi|z|^2$, write $P(z)=e^{-u}p(u)$, where
\[
 p(u)=10^{-3}\sum_{j=0}^7c_j L_j(2u),\qquad
 p_F(u)=10^{-3}\sum_{j=0}^7(-1)^jc_j L_j(2u),\qquad
 L_j(x)=\sum_{i=0}^j\binom ji\frac{(-x)^i}{i!}.
\]
To see that $\dP(\xi)=e^{-\pi|\xi|^2}p_F(\pi|\xi|^2)$, use
\[
 e^{-u}\sum_{j\ge0}t^j L_j(2u)
 =\frac1{1-t}\exp\left(-\frac{1+t}{1-t}u\right).
\]
The Fourier transform of the right side in two dimensions replaces $t$ by $-t$. Comparing coefficients proves the claim.

For $0\le u\le4$ the normalized area of the two circular segments in the overlap is
\[
 g_D(z)=\frac4\pi\int_{\sqrt u/2}^1\sqrt{1-s^2}\dd s
 =\frac{8\sqrt2}{\pi}\int_0^t v^2\sqrt{1-v^2/2}\dd v,
 \qquad t=\sqrt{1-\sqrt u/2}.
\]
For $u\ge4$ the overlap is zero. On $0\le w\le1/2$ one has
\[
 \sqrt{1-w}\ge 1-w/2-w^2/8-w^3/8.
\]
Indeed, subtracting the square of the right side from $1-w$ gives
$w^3(8-9w-2w^2-w^3)/64\ge0$. Since $8\sqrt2/\pi>18/5$ by $\pi<22/7$ and $\sqrt2>99/70$, we obtain
\[
 g_D(z)\ge H(t):=\frac{18}{5}
 \left(\frac{t^3}{3}-\frac{t^5}{20}-\frac{t^7}{224}-\frac{t^9}{576}\right).
\]
Put $u(t)=4(1-t^2)^2$ and $E_{12}(u)=\sum_{j=0}^{12}u^j/j!$. Then $e^u g_D(z)\ge E_{12}(u)H(t)$ on the overlap range.

For any polynomial $p_*$ of degree at most seven define
\[
 \mathcal T_a p_*(y)=(1-y)^7 p_*\left(a+\frac{y}{1-y}\right).
\]
After cancellation this is a polynomial on $[0,1]$. To check $\dP\ge0$ and $P\le g_D$ it suffices to verify nonnegativity on $[0,1]$ for the following three polynomials.

\begin{table}[!htbp]
\centering
\small
\begin{tabular}{@{}lrrr@{}}
\toprule
Polynomial & Degree & Bisections & $\lfloor10^{12}\min b_i\rfloor$\\
\midrule
$\mathcal T_0 p_F$ & 7 & 6 & $57\,688$\\
$-\mathcal T_4 p$ & 7 & 5 & $255\,844$\\
$H(t)E_{12}(u(t))-p(u(t))$ & 57 & 2 & $153\,923\,777$\\
\bottomrule
\end{tabular}
\caption{Exact positivity checks. The last column takes the minimum over every Bernstein coefficient on all intervals after the indicated number of uniform bisections.}
\label{tab:check}
\end{table}

For reproducibility, if $B(t)=\sum_{j=0}^m a_jt^j$, its Bernstein coefficients on $[0,1]$ are
\[
 b_i=\sum_{j=0}^i a_j\frac{\binom ij}{\binom mj},\qquad
 B(t)=\sum_{i=0}^m b_i\binom mi t^i(1-t)^{m-i}.
\]
For each bisection start with $b_i^{(0)}=b_i$ and form
$b_i^{(r+1)}=(b_i^{(r)}+b_{i+1}^{(r)})/2$. The left coefficient vector is $(b_0^{(r)})_{r=0}^m$ and the right one is $(b_r^{(m-r)})_{r=0}^m$. Repeating this operation gives Table~\ref{tab:check}. The Bernstein basis is nonnegative and sums to one. The strict positivity of all three minima thus proves the required inequalities.


\begin{thebibliography}{99}
\small
\raggedright
\setlength{\itemsep}{1.8pt plus 0.4pt minus 0.3pt}
\bibitem{ABM}
S. Avdonin, A. Bulanova and W. Moran,
Construction of sampling and interpolating sequences for multi-band signals. The two-band case,
\emph{Int. J. Appl. Math. Comput. Sci.} \textbf{17} (2007), 143--156.
\doi{10.2478/v10006-007-0013-4}.

\bibitem{BL}
R. Balan and Z. Landau,
Measure functions for frames,
\emph{J. Funct. Anal.} \textbf{252} (2007), 630--676.
\doi{10.1016/j.jfa.2007.07.014}.

\bibitem{Bartel}
F. Bartel,
Required number of points in $L_2$ Marcinkiewicz--Zygmund inequalities,
\arxiv{2608.25886v1} (2026).

\bibitem{BKPSU}
F. Bartel, L. K\"ammerer, K. Pozharska, M. Sch\"afer and T. Ullrich,
Exact discretization, tight frames and recovery via $D$-optimal designs,
\emph{SMAI J. Comput. Math.} \textbf{11} (2025), 607--636.
\doi{10.5802/smai-jcm.136}.

\bibitem{BSU}
F. Bartel, M. Sch\"afer and T. Ullrich,
Constructive subsampling of finite frames with applications in optimal function recovery,
\emph{Appl. Comput. Harmon. Anal.} \textbf{65} (2023), 209--248.
\doi{10.1016/j.acha.2023.02.004}. Theorem numbering as in \arxiv{2202.12625v3}.

\bibitem{BSS}
J. Batson, D. A. Spielman and N. Srivastava,
Twice-Ramanujan sparsifiers,
\emph{SIAM J. Comput.} \textbf{41} (2012), 1704--1721.
\doi{10.1137/090772873}.

\bibitem{BM}
Y. Belov and M. Mironov,
Exponential Riesz bases in $L^2$ on two intervals,
\emph{Int. Math. Res. Not. IMRN} (2024), no.~7, 5403--5433.
\doi{10.1093/imrn/rnad125}.

\bibitem{BK}
L. Bezuglaya and V. Katsnelson,
The sampling theorem for functions with limited multi-band spectrum I,
\emph{Z. Anal. Anwend.} \textbf{12} (1993), 511--534.
\doi{10.4171/ZAA/550}.

\bibitem{BV}
M. Bownik and J. T. van Velthoven,
On exponential frames near the critical density,
\emph{Adv. Math.} \textbf{467} (2025), 110180.
\doi{10.1016/j.aim.2025.110180}.

\bibitem{BVV}
M. Bownik and J. T. van Velthoven,
Frame redundancy and Beurling density,
\arxiv{2509.11887} (2025).

\bibitem{CE}
H. Cohn and N. Elkies,
New upper bounds on sphere packings I,
\emph{Ann. of Math.} (2) \textbf{157} (2003), 689--714.
\doi{10.4007/annals.2003.157.689}.

\bibitem{CKMRV}
H. Cohn, A. Kumar, S. D. Miller, D. Radchenko and M. Viazovska,
The sphere packing problem in dimension $24$,
\emph{Ann. of Math.} (2) \textbf{185} (2017), 1017--1033.
\doi{10.4007/annals.2017.185.3.8}.

\bibitem{CZ}
H. Cohn and Y. Zhao,
Sphere packing bounds via spherical codes,
\emph{Duke Math. J.} \textbf{163} (2014), 1965--2002.
\doi{10.1215/00127094-2738857}.

\bibitem{DPTT}
F. Dai, A. Prymak, V. N. Temlyakov and S. Yu. Tikhonov,
Integral norm discretization and related problems,
\emph{Russian Math. Surveys} \textbf{74} (2019), 579--630.
\doi{10.1070/RM9892}. Theorem numbering as in \arxiv{1807.01353}.

\bibitem{DG}
P. Delsarte, J.-M. Goethals and J. J. Seidel,
Spherical codes and designs,
\emph{Geom. Dedicata} \textbf{6} (1977), 363--388.
\doi{10.1007/BF03187604}.

\bibitem{DLMF}
National Institute of Standards and Technology,
\emph{Digital Library of Mathematical Functions},
\href{https://dlmf.nist.gov/10.19.E3}{10.19.3},
\href{https://dlmf.nist.gov/10.21.E15}{10.21.15} and
\href{https://dlmf.nist.gov/10.21.E32}{10.21.32}.

\bibitem{EV}
U. Enstad and J. T. van Velthoven,
Exponential frames and Riesz sequences at the critical density,
\arxiv{2511.20438v2} (2025).

\bibitem{FYD}
C. Frederick and K. Yacoubou Djima,
Examples of Riesz bases of exponentials for multi-tiling domains and their duals,
\emph{La Matematica} \textbf{3} (2024), 108--123.
\doi{10.1007/s44007-023-00078-7}.

\bibitem{FP}
X.-Y. Fu and S.-T. Peng,
Exponential Riesz bases for two intervals and distributions,
\emph{Sampl. Theory Signal Process. Data Anal.} \textbf{24} (2026), article~3.
\doi{10.1007/s43670-026-00122-x}.

\bibitem{Gor2000}
D. V. Gorbachev,
Extremal problem for entire functions of exponential spherical type, connected with the Levenshtein bound on the sphere packing density in $\R^n$,
\emph{Izvestiya of the Tula State University. Ser. Mathematics, Mechanics, Informatics} \textbf{6} (2000), 71--78 (in Russian).

\bibitem{Gor}
D. V. Gorbachev,
Lower asymptotic bounds for cardinality of designs on the sphere $S^2$ and the ball $B^2$,
\emph{Izvestiya Tul'skogo Gosudarstvennogo Universiteta. Estestvennye Nauki}
(2014), no.~4, 11--25 (in Russian).
\href{https://tidings.tsu.tula.ru/tidings/pdf/web/file/tsu_izv_natural_sciences_2014_04.pdf}{Journal issue}.

\bibitem{Gor2026}
D. V. Gorbachev,
A new lower bound for spherical designs,
Seminar on Analysis, Differential Equations and Mathematical Physics, Rostov-on-Don, 18 June 2026.
Seminar abstract and lecture slides.

\bibitem{H}
X. Huang,
Polynomial spaces are locally Paley--Wiener: spectral geometry and sampling redundancy,
\arxiv{2611.25844v4} (2026).

\bibitem{Kohlenberg}
A. Kohlenberg,
Exact interpolation of band-limited functions,
\emph{J. Appl. Phys.} \textbf{24} (1953), 1432--1436.
\doi{10.1063/1.1721195}.

\bibitem{Klartag}
B. Klartag,
Lattice packing of spheres in high dimensions using a stochastically evolving ellipsoid,
\emph{Invent. Math.} \textbf{244} (2026), 1251--1279.
\doi{10.1007/s00222-026-01412-w}.

\bibitem{KN}
G. Kozma and S. Nitzan,
Combining Riesz bases,
\emph{Invent. Math.} \textbf{199} (2015), 267--285.
\doi{10.1007/s00222-014-0522-3}.

\bibitem{KNd}
G. Kozma and S. Nitzan,
Combining Riesz bases in $\R^d$,
\emph{Rev. Mat. Iberoam.} \textbf{32} (2016), 1393--1406.
\doi{10.4171/RMI/922}.

\bibitem{KNO}
G. Kozma, S. Nitzan and A. Olevskii,
A set with no Riesz basis of exponentials,
\emph{Rev. Mat. Iberoam.} \textbf{39} (2023), 2007--2016.
\doi{10.4171/RMI/1411}.

\bibitem{Laba}
I. {\L}aba,
Fuglede's conjecture for a union of two intervals,
\emph{Proc. Amer. Math. Soc.} \textbf{129} (2001), 2965--2972.
\doi{10.1090/S0002-9939-01-06035-X}.

\bibitem{Landau}
H. J. Landau,
Necessary density conditions for sampling and interpolation of certain entire functions,
\emph{Acta Math.} \textbf{117} (1967), 37--52.
\doi{10.1007/BF02395039}.

\bibitem{LM}
N. Lev and M. Matolcsi,
The Fuglede conjecture for convex domains is true in all dimensions,
\emph{Acta Math.} \textbf{228} (2022), 385--420.
\doi{10.4310/ACTA.2022.v228.n2.a3}.

\bibitem{LS}
Y. Lyubarskii and K. Seip,
Sampling and interpolating sequences for multiband-limited functions and exponential bases on disconnected sets,
\emph{J. Fourier Anal. Appl.} \textbf{3} (1997), 597--615.
\doi{10.1007/BF02648887}.

\bibitem{MSS}
A. W. Marcus, D. A. Spielman and N. Srivastava,
Interlacing families II: Mixed characteristic polynomials and the Kadison--Singer problem,
\emph{Ann. of Math.} (2) \textbf{182} (2015), 327--350.
\doi{10.4007/annals.2015.182.1.8}.

\bibitem{NOU}
S. Nitzan, A. Olevskii and A. Ulanovskii,
Exponential frames on unbounded sets,
\emph{Proc. Amer. Math. Soc.} \textbf{144} (2016), 109--118.
\doi{10.1090/proc/12868}.

\bibitem{OAI}
OpenAI,
\emph{Ten Advances in Mathematics and Theoretical Computer Science} (2026),
Chapter~1, Exponential growth rate of the Cohn--Elkies sphere packing linear program.
\href{https://cdn.openai.com/pdf/ten-proofs-oai.pdf}{Manuscript}.

\bibitem{OC}
J. Ortega-Cerd\`a,
There are no Riesz bases of exponentials in balls and triangles,
\arxiv{2609.18426} (2026).

\bibitem{Seip}
K. Seip,
A simple construction of exponential bases in $L^2$ of the union of several intervals,
\emph{Proc. Edinburgh Math. Soc.} (2) \textbf{38} (1995), 171--177.
\doi{10.1017/S0013091500006295}.

\bibitem{V}
M. S. Viazovska,
The sphere packing problem in dimension $8$,
\emph{Ann. of Math.} (2) \textbf{185} (2017), 991--1015.
\doi{10.4007/annals.2017.185.3.7}.

\bibitem{Wan}
Z. Wan,
Sets with no Riesz bases of exponentials,
\arxiv{2609.16674} (2026).

\bibitem{Xu}
Y. Xu,
Lower bound for the number of nodes of cubature formulae on the unit ball,
\emph{J. Complexity} \textbf{19} (2003), 392--402.
\doi{10.1016/S0885-064X(03)00007-4}.

\bibitem{Yudin}
V. A. Yudin,
Lower bounds for spherical designs,
\emph{Izv. Math.} \textbf{61} (1997), 673--683.
\doi{10.1070/IM1997v061n03ABEH000132}.
\end{thebibliography}
\end{document}